\documentclass{article}

\usepackage{mathtools} 
\usepackage{amssymb}  
\usepackage{amsthm}   
\usepackage{bbm}      
\usepackage{xcolor}   

\usepackage{fullpage}
\usepackage{esint}    
\usepackage{titlesec}
\titleformat{\section}{\centering\large\scshape}{\thesection.}{1em}{}
\titleformat{\subsection}{\bfseries}{\thesubsection}{1em}{}
\usepackage{hyperref} 

\usepackage[capitalise,nameinlink]{cleveref}

\newtheorem{theorem}{Theorem}
\newtheorem{proposition}[theorem]{Proposition}
\newtheorem{lemma}[theorem]{Lemma}

\theoremstyle{definition}
\newtheorem{remark}[theorem]{Remark}

\numberwithin{equation}{section}
\numberwithin{theorem}{section}
\allowdisplaybreaks

\Crefname{theorem}{Theorem}{Theorems}
\Crefname{proposition}{Proposition}{Propositions}
\Crefname{lemma}{Lemma}{Lemmas}
\Crefname{remark}{Remark}{Remarks}

\newcommand\R{\mathbb{R}}
\newcommand\C{\mathbb{C}}
\newcommand\N{\mathbb{N}}
\newcommand\D{\mathbb{D}}
\def\DD{\mathbb D}
\def\SS{\mathbb S}
\def\cD{\mathcal D}\def\cE{\mathcal E}\def\cF{\mathcal F}
\def\cK{\mathcal K}\def\cP{\mathcal P}\def\cS{\mathcal S}
\def\fC{\mathfrak C}
\newcommand\Prob{\mathbb{P}}
\newcommand\Ex{\mathbb{E}}
\newcommand\OO{{\rm O}}

\newcommand{\rd}{{\rm d}}
\newcommand\ii{{\rm i}}
\newcommand\wt{\widetilde}
\newcommand\inner[2]{\langle #1, #2 \rangle}
\newcommand\partialbar{\overline{\partial}}

\renewcommand{\bar}{\overline}
\DeclareMathOperator{\diver}{div}
\DeclareMathOperator{\tr}{tr}
\DeclareMathOperator{\supp}{supp}
\newcommand\hK{\widehat{K}}                 
\newcommand\hC{\widehat{\C}}                
\newcommand\fm{\mathfrak{m}}
\newcommand\fu{\mathfrak{u}}                
\newcommand\fs{\mathfrak{s}}                
\newcommand\fn{\mathfrak{n}}
\newcommand\ball{\DD}                       
\newcommand\balls{{\rm B}_{\SS}}            
\newcommand{\biasc}[1]{{\rm Bias}_{#1}(\C)} 
\newcommand{\biass}[1]{{\rm Bias}_{#1}(\SS)}
\newcommand{\db}{\overline{\partial}}       
\newcommand{\X}{\mathrm{X}}

\renewcommand{\d}{\mathrm{d}}
\newcommand{\1}{\mathbf{1}}
\newcommand{\q}{\mathrm{q}}
\renewcommand{\iota}{\ell}

\begin{document}

\title{Fisher-Hartwig asymptotics for the spherical ensemble\vspace{.5em}}
\author{
Ahmet Keles\thanks{KTH Royal Institute of Technology, Sweden. Email: keles@kth.se}
\and
Gaultier Lambert\thanks{KTH Royal Institute of Technology, Sweden. Email: glambert@kth.se} \textsuperscript{,}\thanks{SISSA, International School for Advanced Studies, Italy.}
}
\date{}
\maketitle

\begin{abstract}
We consider the spherical ensemble, the two-dimensional determinantal Coulomb gas of $N$ particles $u_1,\dots,u_N$ on the unit sphere $\SS\subseteq\R^3$. We prove Fisher-Hartwig asymptotics for this ensemble, i.e. asymptotics of the Laplace transform of linear statistics of a function given by a sum of logarithmic singularities and a smooth function. The novelty of our probabilistic approach is that it treats singularities with positive and negative exponents, and allows the number of singularities and their exponents to grow polynomially in $N$. As a corollary, we prove that the random measures $\prod_{k=1}^N|u-u_k|_{\R^3}^{-\gamma}\,\rd\sigma(u)$ on $\SS$, normalized by their expectation, converge to Gaussian multiplicative chaos for a range of $\gamma$, where $\sigma$ is the uniform probability measure on $\SS$.
\end{abstract}

\tableofcontents

\section{Introduction}

Let $\SS\subseteq\R^3$ be the unit sphere and $\sigma$ the uniform probability measure on $\SS$. We denote by $|\cdot|_{\R^3}$ the Euclidean norm on $\R^3$. The spherical ensemble is the two-dimensional determinantal Coulomb gas on $\SS$, that is the probability measure
\begin{align}\label{eqn:spherical_ensemble}
\rd\Prob_N(u_1,\dots,u_N)=\frac{1}{Z_N}\prod_{1\leq i<j\leq N}|u_i-u_j|_{\R^3}^2\prod_{j=1}^N\rd\sigma(u_j),
\end{align}
where $Z_N$ is the normalization constant, and we denote by $\Ex_N$ the corresponding expectation. The interaction energy is $\sum_{i<j}G_{\SS}(u_i,u_j)$, where
\begin{align*}
G_{\SS}(u,v):=-\log|u-v|_{\R^3}+\log2-\frac12
\end{align*}
is the Green function of $\SS$, normalized so that $\int_{\SS}G_{\SS}(\cdot,v)\,\rd\sigma=0$ (see \eqref{Green}). By \cite{Kri09}, the image of $\Prob_N$ under stereographic projection is the law of the eigenvalues of $A^{-1}B$, where $A,B$ are independent $N\times N$ complex Ginibre matrices. \\

For $f\in L^1(\sigma)$, we consider the centered linear statistic
\begin{align*}
L_N(f):=\sum_{k=1}^Nf(u_k)-N\int_{\SS}f\,\rd\sigma.
\end{align*}
In this paper, we are interested in the exponential moments $\Ex_N[e^{L_N(f)}]$ for functions with logarithmic singularities, namely $f=h+\sum_{i=1}^{\fn}\gamma_iG_{\SS}(\cdot,v_i)$, where $h$ is smooth, $v_1,\dots,v_\fn\in\SS$ are distinct and $\gamma_1,\dots,\gamma_\fn<2$, as the exponential moments are finite if and only if $\gamma_i<2$ for all $i$. Their asymptotics are the two-dimensional analogue of the Fisher-Hartwig asymptotics for Toeplitz determinants. Our main result, in a simplified form, is the following.

\begin{theorem}\label{thm:FH_informal}
There exists an absolute constant $C>0$ such that the following holds for every sufficiently small constant $\kappa>0$. Let $h\in C^{\infty}(\SS)$ be fixed with $\int_{\SS}h\,\rd\sigma=0$. Uniformly in $\fn\leq N^{\kappa}$, $v_1,\dots,v_\fn\in\SS$ with $\min_{i\neq j}|v_i-v_j|_{\R^3}>N^{-1/2+C\kappa}$ and $\gamma_1,\dots,\gamma_\fn\in[-N^{\kappa},2-N^{-\kappa}]$, we have
\begin{align*}
\Ex_N\Big[e^{L_N(h+\sum_i\gamma_iG_{\SS}(\cdot,v_i))}\Big]
=e^{\frac{1}{2}\int_{\SS}|\nabla_{\SS}h|^2\rd\sigma+\frac{1}{2}\sum_i\gamma_ih(v_i)}\prod_{i=1}^\fn N^{\frac{\gamma_{i}^2}{8}}\frac{(2\pi)^{-\frac{\gamma_{i}}{4}}e^{\frac{\gamma_{i}(2-\gamma_{i})}{8}}}{{\rm G}(1-\frac{\gamma_{i}}{2})}
\\
\prod_{1\leq i<j\leq \fn}\Big(\frac{2e^{-1/2}}{|v_i-v_j|_{\R^3}}\Big)^{\frac{\gamma_i\gamma_j}{2}}\big(1+\OO(N^{-\kappa})\big),
\end{align*}
where ${\rm G}$ is the Barnes ${\rm G}$-function and $\nabla_{\SS}$ is the spherical gradient (see \eqref{eqn:nabla_S_defn}).
\end{theorem}

Note that, via the stereographic projection, the spherical ensemble can be viewed as a determinantal Coulomb gas on $\C$, see \eqref{ensemble2}. The equilibrium measure becomes $\frac{\rd^2 z}{\pi(1+|z|^2)^2}$ which is supported on the whole plane. This distinguishes the spherical model from the ensembles considered in \cite{AHM15,LS18,BBNY19,WW19,BDHK25}, where the equilibrium measure is compactly supported.

In Section \ref{subsec:FH}, we discuss Fisher-Hartwig asymptotics and state the general form of Theorem \ref{thm:FH_informal}. In Section \ref{subsec:GMC}, we deduce from it the convergence of the random measures $\prod_{k=1}^N|u-u_k|_{\R^3}^{-\gamma}\,\rd\sigma(u)$, normalized by their expectation, to Gaussian multiplicative chaos, and the leading order of the maximum of $\sum_{k=1}^N\log|u-u_k|_{\R^3}$.

\subsection{Fisher-Hartwig asymptotics}\label{subsec:FH}

For the circular unitary ensemble, the Laplace transform of linear statistics of functions with logarithmic singularities can be viewed as Toeplitz determinants with Fisher-Hartwig symbols. Their asymptotics were conjectured by Fisher and Hartwig \cite{FH68} and established in full generality by Deift, Its and Krasovsky \cite{DIK11} using Riemann-Hilbert methods. These asymptotic formulas play a key role in the study of the characteristic polynomial of one-dimensional ensembles, see e.g. \cite{Web15,BWW18,NSW20,CFLW}.

In $2d$, the corresponding results are relatively recent. Rider and Vir\'{a}g proved that the centered logarithm of the characteristic polynomial of the complex Ginibre ensemble converges to a Gaussian free field \cite{RV07}. This result was extended to random normal matrices \cite{AHM11}, and to matrices with i.i.d. entries \cite{CES23}. For the spherical ensemble, the central limit theorem for linear statistics with log-singularities has been proved recently \cite{CGX26}. The Laplace transform of the linear statistics is harder to analyze. For the complex Ginibre ensemble, Webb and Wong obtained the asymptotics with one singularity by Riemann-Hilbert methods \cite{WW19}. For several singularities at least at mesoscopic distance from each other and a smooth function, the Fisher-Hartwig asymptotics for random normal matrices were obtained in \cite{BDHK25}, for positive powers of the characteristic polynomial, i.e. $\gamma_i\leq0$ in our notation. For matrices with i.i.d. entries, the corresponding results (again, with $\gamma_i\leq0$ in our notation) were obtained in \cite{CL26}. 

Our main result, Theorem \ref{thm:FH} below, establishes Fisher-Hartwig type asymptotics for the spherical ensemble, for exponents of both signs and with an explicit error term which is uniform in the number of singularities and their exponents, both of which may depend on $N$. Here, $\cF_{\iota,\fC}(\SS)$ denotes the class of functions that are smooth on scale $\iota$, defined in \eqref{eqn:cF_defn}.

\begin{theorem}[FH asymptotics]\label{thm:FH}
Let $\fn\in\mathbb{N}$, $\fC\geq1$ and $0<\iota\leq\delta\leq1$. Uniformly in $v_1,\dots,v_\fn\in\SS$ satisfying $\min_{i\neq j}|v_i-v_j|_{\R^3}>\delta$, $\gamma_1,\dots,\gamma_\fn\in(-\infty,2)$ and $h\in\cF_{\iota,\fC}(\SS)$, denoting 
\begin{align*}
\fm:=\fC+\sum_{i=1}^{\fn}|\gamma_i|\log N,\qquad \fs:=1+\sum_{i:\gamma_i>0}\frac{1}{2-\gamma_i},\qquad 
\cE:=\frac{\big((\fn+\fs)\fm\log N\big)^3}{(N\iota^2)^{1/3}},
\end{align*}
if $\cE\ll1$, then for any $v\in\SS$
\begin{align}
\Ex_N\Big[e^{L_N(h+\sum_i\gamma_iG_{\SS}(\cdot,v_i))}\Big]
=e^{\frac{1}{2}\int_{\SS}|\nabla_{\SS}h|^2\rd\sigma+\frac12\sum_i\gamma_i(h(v_i)-\int_{\SS}h\rd\sigma)}\prod_{i=1}^\fn \Ex_N\big[e^{\gamma_i L_N(G_{\SS}(\cdot,v))}\big]\nonumber
\\
\prod_{i<j}\Big(\frac{2e^{-1/2}}{|v_i-v_j|_{\R^3}}\Big)^{\frac{\gamma_i\gamma_j}{2}}\big(1+\OO(\cE)\big). 
\label{eq:FH}
\end{align}
Moreover, by Lemma \ref{lem:Mellin}, each $\Ex_N\big[e^{\gamma_{i} L_N(G_{\SS}(\cdot,v_i))}\big]=N^{\frac{\gamma_{i}^2}{8}}\frac{(2\pi)^{-\frac{\gamma_{i}}{4}}e^{\frac{\gamma_{i}(2-\gamma_{i})}{8}}}{{\rm G}(1-\frac{\gamma_{i}}{2})}(1+\OO(N^{-1/4}))$.
\end{theorem}
Theorem \ref{thm:FH_informal} is the case $\delta=\iota=N^{-1/2+C\kappa}$ of Theorem \ref{thm:FH}.\\

Our proof follows the probabilistic approach based on the loop equation method and fine estimates on the kernel of the determinantal point process. The use of these methods in the study of Fisher-Hartwig asymptotics has been developed in \cite{BF22} for the unitary Brownian motion, in \cite{Kel25} for the Hermitian Brownian motion, and in \cite{BDHK25} for random normal matrices. The novelty of this article is that our approach also covers singularities with $\gamma_i>0$ (corresponding to the negative powers of the characteristic polynomial, which were not treated in prior works) and that the number of singularities and their exponents may grow polynomially in $N$. For $\gamma_i>0$, the singularity attracts the particles, and the one-point function of the biased measure blows up near the singularity. Controlling this is the main new difficulty and it is the origin of the term $\fs$ in the error of Theorem \ref{thm:FH}.

\begin{remark}
Our method applies also to the complex Ginibre ensemble, and more generally to random normal matrices. This would extend the Fisher-Hartwig asymptotics of \cite{BDHK25}, obtained for positive powers of the characteristic polynomial, to negative powers.
\end{remark}

\subsection{Gaussian multiplicative chaos}\label{subsec:GMC}

For $u\in\SS$, we denote
\begin{align*}
\X_N(u):=L_N\big(G_{\SS}(\cdot,u)\big)=-\sum_{k=1}^{N}\log|u-u_k|_{\R^3}+N\Big(\log 2-\frac{1}{2}\Big).
\end{align*}
At the level of fluctuations, $\X_N\sqrt{2}$ converges to the Gaussian free field $\X$ on the sphere (defined in Lemma \ref{lem:GFF}), i.e. the centered Gaussian field on $\SS$ with the covariance
\begin{align*}
\Ex\big[\X(u)\X(v)\big]=G_{\SS}(u,v)=\log\frac{1}{|u-v|_{\R^3}}+\log2-\frac12 .
\end{align*}
To see this, we note that Theorem \ref{thm:FH} with no singularity gives $\Ex_N[e^{L_N(h)}]\to e^{\frac{1}{2}\int_{\SS}|\nabla_{\SS}h|^2\rd\sigma}$ for every fixed smooth function $h$. So $L_N(h)$ is asymptotically a centered Gaussian with variance $\int_{\SS}|\nabla_{\SS}h|^2\rd\sigma$. By polarization, the covariance of $L_N(f)$ and $L_N(g)$ is asymptotically $\int_{\SS}\nabla_{\SS}f\cdot\nabla_{\SS}g\,\rd\sigma$. Consequently, at least formally, the covariance of $\X_N(u)$ and $\X_N(v)$ is approximated by
\begin{align*}
\int_{\SS}\nabla_{\SS}G_{\SS}(\cdot,u)\cdot\nabla_{\SS}G_{\SS}(\cdot,v)\,\rd\sigma=\frac{1}{2}G_{\SS}(u,v),
\end{align*}
by \eqref{Green} and integration by parts.

For $\alpha\in(-2,2)$, let $\nu_{\alpha}$ be the Gaussian multiplicative chaos (GMC) measure associated to $\X$ \cite{Kah85,RV14,Ber17}, formally given by
\begin{align*}
\nu_{\alpha}(A)=\int_A e^{\alpha\X(u)-\frac{\alpha^2}{2}\Ex[\X(u)^2]}\rd\sigma(u),\qquad {\rm for}\ A\subseteq\SS.
\end{align*}
Rigorously, $\nu_{\alpha}$ is the limit in probability, as $\varepsilon\to0$, of the same expression with $\X$ replaced by $\X_\varepsilon$, the convolution of $\X$ with a bump function on scale $\varepsilon$. This limit is non-trivial and does not depend on the convolution kernel \cite{Ber17}. We also define
\begin{align*}
\nu_{\gamma,N}(A):=\int_A\frac{e^{\gamma\X_N(u)}}{\Ex_N\big[e^{\gamma\X_N(u)}\big]}\rd\sigma(u)=\int_A\frac{\prod_{k=1}^{N}|u-u_k|_{\R^3}^{-\gamma}}{\Ex_N\big[\prod_{k=1}^{N}|u-u_k|_{\R^3}^{-\gamma}\big]}\rd\sigma(u).
\end{align*}
By rotational invariance of the ensemble, the denominator does not depend on $u$, and it is explicit by Lemma \ref{lem:Mellin}.

Convergence of powers of the characteristic polynomial to the GMC measure was first established for the circular unitary ensemble in the $L^2$-phase \cite{Web15}. Subsequently, this result was extended to the whole subcritical phase in \cite{NSW20}. For Hermitian ensembles, see \cite{BWW18,CFLW}. For the circular $\beta$-ensemble, convergence in the subcritical phase was proved in \cite{LN24} and the Fisher-Hartwig asymptotics were obtained in \cite{CMNN26}. In this context, the convergence to the GMC in a two-dimensional field was first obtained from random matrix dynamics \cite{BF22,Kel25}. For random normal matrices, including the complex Ginibre ensemble, this convergence was established in the subcritical phase in \cite{BDHK25}, extended to the matrices with i.i.d. entries in \cite{CL26}, and to the critical case in the i.i.d. setting in \cite{CFG26}.

\begin{theorem}[Convergence to GMC]\label{thm:GMC}
For any $\gamma\in(-2\sqrt{2},1)$ and any continuous function $\varphi:\SS\to\R$,
\begin{align*}
\int_{\SS}\varphi\,\rd\nu_{\gamma,N}\xrightarrow[N\to\infty]{}\int_{\SS}\varphi\,\rd\nu_{\gamma/\sqrt{2}}\qquad {in\ distribution}.
\end{align*}
\end{theorem}

\begin{remark}
The subcritical phase of $\nu_{\gamma/\sqrt2}$ is $|\gamma|<2\sqrt2$ and Theorem \ref{thm:GMC} covers its part $\gamma\in(-2\sqrt{2},1)$. This restriction comes from pairs of points at distance less than $N^{-1/2+c}$ in the proof of Theorem \ref{thm:GMC}, where we use the asymptotics of $\Ex_N[e^{2\gamma\X_N(u)}]$, which is not finite if $\gamma>1$. For $\gamma\geq2$, the measure $\nu_{\gamma,N}$ is already not defined, since $\Ex_N[e^{\gamma\X_N(u)}]=\infty$. We expect Theorem \ref{thm:GMC} to hold for $\gamma\in[1,2)$ as well, but proving it would require Fisher-Hartwig asymptotics for merging singularities.
\end{remark}

Since the one-point correlation function of the spherical ensemble is uniform, $\Ex_N[\X_N(u)]=N\int_{\SS}G_{\SS}(\cdot,u)\,\rd\sigma =0$ by \eqref{Green}. Hence $-\X_N(u)=\log(\prod_{k=1}^N|u-u_k|_{\R^3})-N(\log2-\frac{1}{2})$ is already centered. The leading order of the maximum of the logarithm of the characteristic polynomial was obtained for the complex Ginibre ensemble in \cite{Lam20}, for random normal matrices in \cite{BDHK25}, and for matrices with i.i.d. entries in \cite{CL24}. Theorem \ref{thm:max} below is the analogue of these results for the spherical ensemble and it is a standard corollary of our main theorems.

\begin{theorem}\label{thm:max}
For any $\varepsilon>0$,
\begin{align*}
\lim_{N\to\infty}\Prob_N\Big(\Big(\frac{1}{\sqrt{2}}-\varepsilon\Big)\log N\leq\max_{u\in\SS}\big(-\X_N(u)\big)\leq\Big(\frac{1}{\sqrt{2}}+\varepsilon\Big)\log N\Big)=1.
\end{align*}
\end{theorem}
\subsection{Conventions}\label{subsec:conventions}

\paragraph{Constants and asymptotic notation.} Throughout, $N$ is large and all the other parameters may depend on $N$. We denote by $C,c>0$ generic constants, which may change from line to line and depend only on the fixed compact set $\cK$ below, and by $D>0$ an arbitrarily large constant. We write $a=\OO(b)$ if $|a|\leq Cb$, $a\lesssim b$ if $0\leq a\leq Cb$, and $a\ll b$ if $a/b\to0$ as $N\to\infty$.

\paragraph{Sphere and plane.} $\SS\subset\R^3$ is the unit sphere and $\sigma$ the uniform probability measure on it. We write $|\cdot|_{\R^3}$ for the Euclidean norm in $\R^3$ and $|\cdot|$ for the modulus in $\C$, and
\begin{align*}
\balls(v,r):=\{u\in\SS:|u-v|_{\R^3}<r\},\qquad \ball(z,r):=\{w\in\C:|w-z|<r\},
\end{align*}
for $v\in\SS$, $z\in\C$ and $r>0$. $\cK\subset\C$ denotes a fixed large compact set containing the origin. On $\C$ we use
\begin{align*}
\partial=\frac{1}{2}\big(\partial_x-\ii\partial_y\big),\qquad \partialbar=\frac{1}{2}\big(\partial_x+\ii\partial_y\big),\qquad \Delta=\partial\partialbar=\frac14\big(\partial_x^2+\partial_y^2\big).
\end{align*}
For $U\subseteq\C$ and a twice differentiable function $f$ on $U$, we write $\|f\|_{\mathcal{C}^2(U)}:=\sup_{U}\max_{i+k=2}|\partial^i\partialbar^k f|$.

\paragraph{Linear statistics.} For $f:\SS\to\R$ we write $\sigma(f):=\int_{\SS}f\,\rd\sigma$ and
\begin{align*}
L_N(f):=\sum_{k=1}^{N}f(u_k)-N\sigma(f),\qquad \inner{f_1}{f_2}:=\int_{\SS}\nabla_{\SS}f_1\cdot\nabla_{\SS}f_2\,\rd\sigma
\end{align*}
where $\nabla_{\SS}$ is as in \eqref{eqn:nabla_S_defn}.

\paragraph{Function spaces.} For $\varepsilon\in(0,1]$ and $U\subseteq\SS$, the class of local functions at scale $\varepsilon$ is
\begin{align*} 
\cS_{\varepsilon}(U):=\big\{\phi:\SS\to\R: \supp(\phi)\subseteq \balls(\omega,\varepsilon)\cap U\text{ for some }\omega\in\SS,\ \|\nabla_{\SS}^{k}\phi\|_{\infty}\leq\varepsilon^{-k}\text{ for }k=0,1,2\big\},
\end{align*}
and, for $\fC\geq1$, the class of their linear combinations at scales at least $\varepsilon$ and with total weight at most $\fC$ is
\begin{align} \label{eqn:cF_defn}
\cF_{\varepsilon,\fC}(U):=\Big\{\sum_{i=1}^{M}\alpha_i f_i:M\in\N,\ f_i\in\cS_{\varepsilon_i}(U)\ {\rm with}\ \varepsilon_i\in[\varepsilon,1],\ \sum_{i=1}^{M}|\alpha_i|\leq\fC\Big\}.
\end{align}
The singularities are as in Theorem \ref{thm:FH}: $\fn\in\mathbb{Z}^+$ is their number, $v_1,\dots,v_\fn\in\SS$ their locations, and $\gamma_1,\dots,\gamma_\fn\in(-\infty,2)$ their prefactors. The bias functions are
\begin{align*} 
\biass{\varepsilon,\delta,\fC}:=\Big\{\sum_{i=1}^{\fn}\gamma_iG_{\SS}(\cdot,v_i)+f\ \Big|\  \gamma_1,\dots,\gamma_{\fn}\in(-\infty,2),\ \min_{i\neq j}|v_i-v_j|_{\R^3}>\delta, \ f\in\cF_{\varepsilon,\fC}(\SS)\Big\},
\end{align*}
where we omit the dependence on the number of singularities $\fn$ from the notation. For such a bias we denote
\begin{align}\label{eqn:fm}
\fm:=\fC+\sum_{i=1}^{\fn}|\gamma_i|\log N,\qquad \fs:=\sum_{i:\gamma_i>0}\frac{1}{2-\gamma_i}.
\end{align}

\paragraph{Bump functions.} A bump function on scale $\varepsilon$ around $v\in\SS$ is a radial function $\chi:\SS\to[0,1]$ such that $\chi=1$ on $\balls(v,\varepsilon)$, $\supp(\chi)\subseteq\balls(v,2\varepsilon)$ and $\|\nabla^k_{\SS}\chi\|_{\infty}\leq C\varepsilon^{-k}$ for $k=0,1,2$. In particular $\chi,1-\chi\in\cF_{\varepsilon,C}(\SS)$.

\paragraph{Regularized Green function.} For $v\in\SS$, we denote by $\Psi_v$ an $\eta$-scale regularization of $G_{\SS}(\cdot,v)$, i.e. a smooth function such that $\Psi_v=G_{\SS}(\cdot,v)$ outside $\balls(v,\eta)$ and $\Psi_v\in\cF_{\eta,C\log N}(\SS)$. We denote by $\Upsilon_v:=G_{\SS}(\cdot,v)-\Psi_v$ the corresponding local singularity, which is supported in $\balls(v,\eta)$.

\paragraph{Scales.} We use the following mesoscopic scales:
\begin{itemize}
\item $\theta:=N^{-1/2}(\log N)^{1/2}$, the minimal mesoscopic scale, below which the kernel estimates of Section \ref{sec:kernel} are not available;
\item $\eta$, the localization scale: the scale of the bump functions $\chi_i$ around the singularities $v_i$ in Sections \ref{sec:loop} to \ref{sec:proofs};
\item $\iota$, the regularity scale of the smooth part: $h\in\cF_{\iota,\fC}(\SS)$ in Section \ref{sec:proofs};
\item $\delta$, the separation scale of the singularities: $\min_{i\neq j}|v_i-v_j|_{\R^3}>\delta$.
\end{itemize}
They are ordered as
\begin{align*}
\theta\ll\eta\ll\iota\leq\delta\leq1 .
\end{align*}
In Section \ref{sec:kernel}, $\varepsilon\geq C\theta$ denotes a generic mesoscopic scale. Its results are applied with $\varepsilon=\eta$, and at smaller scales.

\bigskip

\paragraph{Acknowledgements.} This research is supported by a starting grant from the Swedish Research Council (VR) and the Ragnar S{\"o}derberg Foundation through the Swedish Foundations’ Starting Grant programme.

\paragraph{Use of AI.} The authors used Claude to assist with correcting grammatical errors and identifying typographical errors. All mathematical ideas, results and proofs are the authors' own and the authors take full responsibility for the content of the paper.

\section{Geometric structure}

\subsection{Stereographic projection}

Let $\mathbb S = \{u\in\R^3 : |u|_{\R^3} =1\}$. The sphere carries two compatible geometric structures: a 2d Riemannian manifold equipped with the metric induced by the Euclidean embedding  \(\SS\hookrightarrow \mathbb R^3\); and a Riemann surface identified with \(\widehat{\mathbb C}=\C\cup\{\infty\}\) through stereographic projections. These two differential structures are equivalent: we introduce complex coordinates on the sphere using the following inverse stereographic projection: 
\begin{equation} \label{stereo}
\fu : \widehat{\C} \to \mathbb S , \qquad 
\fu(z)=  \frac{(2\operatorname{Re}z,\,2\operatorname{Im}z,\,|z|^2-1)}{1+|z|^2} , \qquad
\qquad z\in\widehat{\C}.
\end{equation}

The sphere is also homogeneous: the rotation group \(SO(3)\) acts (transitively) by isometries on  $\mathbb S$. 
Under stereographic projection, this action becomes the \(SU(2)\)-M\"obius action on \(\widehat{\mathbb C}\). 
For every M\"{o}bius transformation $\varphi\in PSU(2)$, there is a unique \(R\in SO(3)\) such that 
\[
R \,\fu(z)=\fu(\varphi(z)), \qquad z\in\widehat{\C}.
\]
This allows us to define a stereographic chart at every point $v\in\mathbb S$. For every $z\in\C$, we choose an $SU(2)$ map $\varphi_z:{\hC}\to{\hC}$, mapping $z$ to $0$:
\begin{align*}
\varphi_z(\xi)=\frac{\xi-z}{\xi\bar{z}+1}\quad {\rm for}\ z\in\C,\quad {\rm and}\quad \varphi_{\infty}(\xi)=\frac{1}{\xi}.
\end{align*}
For every $v\in\SS$, there exists a unique rotation $R_{v}\in SO(3)$ satisfying
\begin{align*} 
R_{v}\circ \fu=\fu \circ \varphi_{\fu^{-1}(v)}^{-1}.
\end{align*}
In particular, $R_v$ maps the south pole of $\SS$ to $v$. Using this, we define the inverse stereographic projection with any south pole $v\in\SS$ by
\begin{align*} 
\fu_{v}=\fu\circ \varphi_{\fu^{-1}(v)}^{-1}=R_v\circ\fu.
\end{align*}
In particular, $\fu_{v}$ maps $0\in\C$ to $v\in\SS$. For any $z,w\in\hC$ we have
\begin{align*}
|\fu(z)-\fu(w)|_{\R^3}=\frac{2|z-w|}{\sqrt{(1+|z|^2)(1+|w|^2)}}.
\end{align*}
Note that $|\fu_{v}(z)-\fu_{v}(w)|_{\R^3}=|R_v\fu(z)-R_v\fu(w)|_{\R^3}=|\fu(z)-\fu(w)|_{\R^3}$. This implies $|\fu(\varphi_{\xi}(z))-\fu(\varphi_{\xi}(w))|_{\R^3}=|\fu(z)-\fu(w)|_{\R^3}$.\\

We equip $\mathbb S$ with the uniform probability measure $\sigma$ and define 
\begin{equation*} 
\lambda(z)=\frac1{(1+|z|^2)^2}, \qquad \rd\lambda(z)=\lambda(z)\frac{\rd^2z}{\pi}, \qquad z\in\C,
\end{equation*}
so that $\rd\lambda$ is the pull-back of $\sigma$ under \eqref{stereo}. More explicitly, for any integrable function $f$ on the unit sphere and $v\in\SS$ we have
\begin{align*} 
\int_{\SS}f(u)\,\rd\sigma(u)=\int_{\C}f(\fu_{v}(z))\,\rd\lambda(z).
\end{align*}

\subsection{Gaussian free field}

We recall the Gaussian free field on the sphere, see e.g. \cite{DKRV16}.

\begin{lemma}\label{lem:GFF}
Let 
\[
\dot{H}^1(\mathbb S)
= \left\{
f\in L^1(\sigma):\int_{\mathbb S} f\,\rd\sigma=0 ,   \int_{\mathbb S} |\nabla_{\mathbb S}f|^2\,\rd\sigma<\infty
\right\}.
\]
On this form domain, \(-\Delta_{\mathbb S}\) is positive (self-adjoint) because of the spectral gap. 
Then $(-\Delta_{\mathbb S})^{-1}$ is well-defined and by \eqref{Green}, its kernel is $2 G_{\mathbb S}$:
\begin{align*}
(-\Delta_{\mathbb S})^{-1} f : v\mapsto  2\int G_{\mathbb S}(u,v) f(u) \rd\sigma(u) , \qquad f\in C(\mathbb S). 
\end{align*}
Then, $(-\Delta_{\mathbb S})^{-1}$ is Hilbert-Schmidt and positive on  $L^2_0(\sigma)$.
So, there is a mean-zero Gaussian process $\X$ with covariance kernel $G_{\mathbb S}$  defined without zero-mode. This means that for any non-trivial function $f\in L^2_0(\sigma)$: 
\[
\X(f) \sim \mathcal{N}(0, \Sigma(f)) , \qquad 
\Sigma(f) = \int f(u)f(v) G_{\mathbb S}(u,v) \rd\sigma(u) \rd\sigma(v)  >0 
\]
and 
\[
\int_{\mathbb S} \X(u) \,\rd\sigma(u) = 0. 
\]
We call $\X$ the \emph{spherical Gaussian free field}.
\end{lemma}

\subsection{Ward identity on the sphere}

The starting point of our analysis is the following loop equation, or Ward identity, for the biased spherical ensemble. Such identities go back to \cite{Joh98} for Hermitian random matrices; for two-dimensional Coulomb gases, see e.g. \cite{AHM15,BBNY19,LS18}.\\

For a measurable function $g : \mathbb S \to \R$, smooth with isolated singularities, such that $e^g : \mathbb S \to [0,\infty]$ is integrable, we define the tilted measure
\begin{align*} 
\d\mathbb P_N^g =
\frac{e^{\sum_j g(u_j)}}{\mathbb E_N[e^{\sum_j g(u_j)}]}\,
\d\mathbb P_N .
\end{align*}
The function $g$ is allowed to vary with $N$ and under these assumptions $0< \mathbb E_N[e^{\sum_j g(u_j)}]<\infty$. 
Then, for a smooth vector field $X \in T\mathbb{S}$, integrating by parts:  
\begin{equation}\label{Ward}
\mathbb E_N^g\bigg[
\sum_j \operatorname{div}_{\mathbb S}X(u_j)
+\sum_j Xg(u_j)
-2\sum_{j\neq k} X(u_j)\cdot \nabla_{\mathbb S,u_j} G_{\SS}(u_j,u_k)
\bigg]=0
\end{equation}
with $X(g) = X \cdot \nabla_{\mathbb S} g$.
Let $L_N := \textstyle\sum_k \delta_{u_k} - N \sigma$
and 
\begin{equation}\label{Ani}
A := \sum_k \bigg(  \sum_{j: j\neq k} X(u_j)\cdot  \nabla_{\mathbb S,u_j} G_{\SS}(u_j,u_k) - N \int_{\mathbb S} X(u)\cdot\nabla_{\mathbb S,u} G_{\SS}(u,u_k) \rd\sigma(u) \bigg)
\end{equation}
Substituting into \eqref{Ward}, we obtain 
\[
\mathbb E_N^g\bigg[
\sum_j \operatorname{div}_{\mathbb S}X(u_j) +L_N (Xg) -2A\bigg] +  N\int_{\mathbb S} X g \,  \d\sigma 
=2 N \, \mathbb E_N^g\bigg[ \sum_k \int_{\mathbb S} X(u)\cdot\nabla_{\mathbb S,u} G_{\SS}(u,u_k) \rd\sigma(u)\bigg] 
\]
If $X=\nabla_{\mathbb S}f$ with $\sigma(f)=0$ and $f$ smooth, integrating by parts and using the distributional identity \eqref{Green},  we obtain for $v\in \mathbb{S}$
\[
\int_{\mathbb S} X(u)\cdot\nabla_{\mathbb S,u} G_{\SS}(u,v) \rd\sigma(u)
= -\int_{\mathbb S} f(u) \Delta_{\mathbb S} G_{\SS}(u,v) \,\rd\sigma(u)
=\frac{f(v)}{2} 
\]
Since $\int X g \,  \d\sigma  = \langle f,g\rangle $, this implies that
\begin{equation}\label{Ward2}
\mathbb E_N^g\big[ L_N(f) \big] 
= \langle f,g \rangle + \frac {\mathbb E_N^g\big[ L_N\big( \Delta_{\mathbb S} f \big) + L_N(Xg)-2A\big]}{N}.
\end{equation}

\section{Kernel approximation}\label{sec:kernel}

The spherical ensemble \eqref{eqn:spherical_ensemble} can be viewed in stereographic coordinates \eqref{stereo} as
\begin{align} \label{ensemble}
\rd\wt{\mathbb{P}}_N : (z_1,\dots, z_N) \in \C^N \mapsto
\frac1{\wt{Z}_N N!}
\prod_{1\le i<j\le N}|z_i-z_j|^2
\prod_{j=1}^N \bigg(\frac{1}{1+|z_j|^2 } \bigg)^{N-1} \rd\lambda(z_j)
\end{align}
where $\wt{Z}_N = Z_N 2^{-N(N-1)}/ N!$.

\subsection{Determinantal structure and correlation kernel}\label{subsec:det_structure}

To make the determinantal structure explicit we work in coordinates. 
By \eqref{ensemble}, one can write
\begin{align} \label{ensemble2}
\rd\wt{\mathbb{P}}_N : (z_1,\cdots, z_N) \in \C^N \mapsto \frac1{N!}\det[K_N(z_i,z_j)] \prod_{j=1}^N \frac{1}{(1+|z_j|^2)^{N+1}}\frac{\rd^2 z_j}{\pi} ,
\end{align}
where $K_N(z,w)=N(1+z\overline w)^{N-1}$ the Bergman kernel, i.e. the reproducing kernel for the space
\[
\mathcal{P}_{N-1} = \bigg\{ f: \C\to\C : \text{$f$ analytic } \int |f(z)|^2 \rd\mu_N(z) <\infty \bigg\} ,\quad 
\mu_N(z) := \frac1{(1+|z|^2)^{N+1}}, \quad \rd\mu_{N}(z)=\mu_{N}(z)\frac{\rd^2z}{\pi}.
\]
This is just the space of polynomials of degree at most $N-1$ equipped with the norm $L^2(\C, \rd\mu_N)$.

\begin{proof}[Proof of \eqref{ensemble2}]
We can write $\rd\wt{\mathbb{P}}_N$: 
\[
\frac{\big|\det[z_i^{j-1}]_{i,j=1}^{N}\big|^2}{\wt{Z}_N N!} \prod_{j=1}^{N} \rd\mu_N(z_j).
\] 
Using the biorthogonal formalism and that the weight is radial:
\begin{equation}\label{eqn:radial}
\wt{Z}_N = \prod_{k=0}^{N-1} \varkappa_k , \qquad \varkappa_k  = \int_\C |z|^{2k} \rd\mu_N(z)= \int_{\R_+}  \frac{t^{k} }{(1+t)^{N+1}} \rd t
\end{equation}
and 
\begin{align*} 
\rd\wt{\mathbb{P}}_N : \qquad   \frac{1}{N!}  \det[K_N(z_i,z_j)]_{i,j=1}^{N} \prod_{i=1}^{N} \rd\mu_N(z_i)  , \qquad 
K_N(z,w) = \sum_{k=0}^{N-1} \frac{z^k \overline{w}^k}{\varkappa_k}.
\end{align*}
Integrating by parts: $\varkappa_k = \frac{k!}{N\cdots (N-k)} = \frac1N {N-1 \choose k}^{-1}$ for $k=0,\dots,N-1$, then using the binomial formula, we conclude that 
\begin{align*} 
K_N(z,w) =  N \sum_{k=0}^{N-1}  {N-1 \choose k} z^k \overline{w}^k  = N (1+ z \overline{w} )^{N-1}.
\end{align*}
It follows from the proof that the partition function 
$\wt{Z}_N = N^{-N} \prod_{k=0}^{N-1} {N-1 \choose k}^{-1}$.
\end{proof}

In the sequel, we write 
\begin{align*} 
\hK_N(z,w)=N\left(\frac{1+z\overline w}{\sqrt{(1+|z|^2)(1+|w|^2)}}\right)^{N-1}
\end{align*}
for the correlation kernel with respect to $L^2(\rd\lambda)$. This is the natural weight to evaluate the kernel with respect to, because for any integrable function $f$ on $\SS^{k}$ we have by the change of variables
\begin{align*} 
\int_{\SS^{k}}f(u_1,\dots,u_k)\prod_{i=1}^{k}\rd\sigma(u_i)=\int_{\C^{k}}f(\fu_{v}(z_1),\dots,\fu_{v}(z_k))\prod_{i=1}^{k}\rd\lambda(z_i).
\end{align*}

We also record the following observation which will be used in the proof of Lemma \ref{lem:Mellin}.

\begin{lemma} \label{lem:rad}
For $n\ge k\ge 1$, let 
\begin{align*} 
B(k;n)
:= \int_0^1 x^{n-k}(1-x)^{k-1}\,\d x
= \int_0^\infty \frac{t^{k-1}}{(1+t)^{n+1}}\,\d t
= \frac{\Gamma(k)\Gamma(n+1-k)}{\Gamma(n+1)}.
\end{align*}
We define ${\rm Beta}'(k,n)$ as the probability law with density 
\(t\in\R_+ \mapsto \frac1{B(k;n)} \frac{t^{k-1}}{(1+t)^{n+1}}\)
and ${\rm Beta}(n,k)$ as the probability law with density 
\(x\in[0,1] \mapsto \frac{x^{n-k}(1-x)^{k-1}}{B(k;n)}\). Under $\wt{\mathbb P}_N$, $\{\boldsymbol{R}_j =|z_j|^2\}_{j=1}^N$ are independent random variables and there is an ordering such that $\boldsymbol{R}_k \sim  {\rm Beta}'(k,N)$ (equivalently \(\frac{1}{1+R_k}\sim \mathrm{Beta}(N,k)\)) for $k\in[\![N]\!]$. 
\end{lemma}

\begin{proof} $\wt{\mathbb P}_N$ is a determinantal point process with kernel $K_N(z,w)=\sum_{k=0}^{N-1}\frac{z^k \overline{w}^k}{\varkappa_k}$ with respect to the radial measure $\rd\mu_N$. By \cite[Theorem 4.7.1]{HKPV09}, the set $\{\boldsymbol{R}_j\}_{j=1}^N$ has the same law with the set of independent random variables with densities on $\R_+$ proportional to $\frac{t^{k-1}}{(1+t)^{N+1}}$ for $k=1,\dots,N$, which are ${\rm Beta}'(k,n)$. The second claim of the lemma follows from the change of variable $x=\frac{1}{1+t}$.
\end{proof}

\subsection{Biased measure}

Given $g:\SS\to\R$ in $L^1(\rd\sigma)$ with $\Ex_{N}[e^{L_N(g)}]<\infty$, the $g$-biased measure on the sphere is defined as
\begin{align*} 
\rd\Prob_N^{g}=\frac{e^{L_N(g)}}{\Ex_{N}[e^{L_N(g)}]}\rd\Prob_N.
\end{align*}

Recall the classes $\cS_{\varepsilon}(U)$ and $\cF_{\varepsilon,\fC}(U)$ from Subsection \ref{subsec:conventions}. Note that there exists a universal constant $C$ such that $\cF_{\varepsilon,\fC}(U)\subset \cF_{2\varepsilon,C\fC}(U)$. Hence changing $\varepsilon$ by a factor of order $1$ only changes $\fC$ by a factor of order $1$. We also record the following simple observation about the function class $\cF$.
\begin{lemma}\label{lem:func_class}
Let $\varepsilon_1,\varepsilon_2\in(0,1]$, $\fC_1,\fC_2\geq 1$, $U,V\subseteq \SS$, $f\in\cF_{\varepsilon_1,\fC_1}(U)$, and $g\in\cF_{\varepsilon_2,\fC_2}(V)$. Then
\begin{enumerate}
\item[{\rm (i)}] $f+g\in\cF_{\min(\varepsilon_1,\varepsilon_2),\,\fC_1+\fC_2}(U\cup V)$,
\item[{\rm (ii)}] $fg\in\cF_{\min(\varepsilon_1,\varepsilon_2),\,4\fC_1\fC_2}(U\cap V)$.
\end{enumerate}
Moreover, if $f=\sum_{i}\alpha_if_i$ and $g=\sum_j\beta_jg_j$ are decompositions as in the definition, then the decompositions of $f+g$ and $fg$ below consist of functions supported in $\bigcup_i\supp(f_i)\cup\bigcup_j\supp(g_j)$ and in $(\bigcup_{i}\supp(f_i))\cap(\bigcup_{j}\supp(g_j))$, respectively.
\end{lemma}

\begin{proof}
Consider the decompositions $f=\sum_{i}\alpha_if_i$ such that $f_i\in\cS_{r_i}(\SS)$, $r_i\in[\varepsilon_1,1]$, $\sum_i|\alpha_i|\le\fC_1$, and $g=\sum_{j}\beta_jg_j$ such that $g_j\in\cS_{r_j'}(\SS)$, $r_{j}'\in[\varepsilon_2,1]$, $\sum_j|\beta_j|\le\fC_2$.

The claim (i) and the claims about the supports are immediate from the definition of the function space $\cF$. We have $fg=\sum_{i}\sum_{j}\alpha_i\beta_j\,f_ig_j$. Note that for $m=0,1,2$:
\begin{align*}
\|\nabla^m_{\SS}(f_ig_j)\|_\infty\leq\sum_{k=0}^{m}{m \choose k}\|\nabla^{k}_{\SS}f_i\|_\infty\|\nabla^{m-k}_{\SS}g_j\|_\infty \leq\sum_{k=0}^{m}{m \choose k}r_{i}^{-k}(r_j')^{-(m-k)}\leq 4\min(r_i,r_j')^{-m}.
\end{align*}
Hence $\frac{f_ig_j}{4}\in\cS_{\min(r_i,r'_j)}(\SS)$. Moreover $\sum_{i,j}4|\alpha_i\beta_j|=4\big(\sum_i|\alpha_i|\big)\big(\sum_j|\beta_j|\big)\leq 4\fC_1\fC_2$.
\end{proof}

Recall the bias functions $\biass{\varepsilon,\delta,\fC}$ and the quantity $\fm$ from \eqref{eqn:fm}. For every $g\in\biass{\varepsilon,\delta,\fC}$, $\varepsilon\in(N^{-1/2},1]$, and $u\in\SS\setminus\bigcup_{i:\gamma_i>0}\balls(v_i,\varepsilon)$ we have
\begin{align*} 
g(u)\leq \sum_{i:\gamma_i>0} \gamma_i\log\frac{1}{|u-v_i|_{\R^3}}+\sum_{i}|\gamma_i|+f(u)\leq \fm
\end{align*}
and similarly, for every $u\in\SS\setminus\bigcup_{i}\balls(v_i,\varepsilon)$
\begin{align*} 
|g(u)|\leq \sum_{i=1}^{\fn}|\gamma_i G_{\SS}(u,v_i)|+|f(u)|\leq \fm.
\end{align*}
Moreover, for every $u\in\SS\setminus\bigcup_{i}\balls(v_i,\varepsilon)$
\begin{align} \label{eqn:derivative_g_upper}
\|\nabla_{\SS}^{k}g(u)\|_{\infty}\leq C\frac{\fC+\sum_{i}|\gamma_i|}{\varepsilon^{k}} \quad {\rm for}\ k=1,2.
\end{align}

We also define stereographic counterparts as follows: $\rd\wt{\Prob}_N^{g}=\frac{e^{L_N(g)}}{\Ex_{N}[e^{L_N(g)}]}\rd\wt{\Prob}_N$ for
\begin{align*} 
g\in\biasc{\varepsilon,\delta,\fC} :&=\{g:\hC\to\R:g\circ\fu^{-1}\in\biass{\varepsilon,\delta,\fC}\}
\\
&=\Big\{\sum_{i=1}^{\fn}\gamma_i\big(\Phi(\cdot,\zeta_i)-\frac{1}{2}\big)+f\ \Big|\  \gamma_1,\dots,\gamma_{\fn}\in(-\infty,2),\ \min_{i\neq j}|\fu(\zeta_i)-\fu(\zeta_j)|_{\R^3}>\delta,\ f\in\cF_{\varepsilon,\fC}(\C)\Big\}
\end{align*}
where
\begin{align*} 
\Phi(z,w)=G_{\SS}(\fu(z),\fu(w))+\frac{1}{2}=-\frac{1}{2}\log\Big(\frac{|z-w|^2}{(1+|z|^2)(1+|w|^2)}\Big),\quad  \cF_{\varepsilon,\fC}(\C):=\big\{f:\hC\to\R:f\circ\fu^{-1}\in\cF_{\varepsilon,\fC}(\SS)\big\}.
\end{align*}
Notice that as $G_{\SS}\geq-1/2$, $\Phi$ is always non-negative and \eqref{eqn:derivative_g_upper} yields for $g\in\biasc{\varepsilon,\delta,\fC}$ and $z\in\cK\setminus\bigcup_{i}\ball(\zeta_i,\varepsilon)$:
\begin{align} \label{eqn:derivative_g_upper2}
\|D^{k}g(z)\|_{\infty}\leq C\frac{\fC+\sum_{i}|\gamma_i|}{\varepsilon^{k}}, \quad {\rm for}\ k=1,2
\end{align}
for a constant $C>0$ depending only on $\cK$.

For any $\varepsilon>0$ and $g\in\biasc{\varepsilon,\delta,\fC}$ we define
\begin{align*} 
\mu_{N}^{g}(z)=\mu_{N}(z)e^{g(z)},\quad \rd\mu_{N}^{g}(z)=\mu_{N}^{g}(z)\frac{\rd^2z}{\pi}
\end{align*}
and similarly to Subsection \ref{subsec:det_structure}, denote by $K_N^{g}$ the reproducing kernel with respect to $\rd\mu_{N}^{g}$ for $\cP_{N-1}$. Analogously, we define
\begin{equation} \label{eqn:hat_defn}
\widehat{K}_N^{g}(z,w)=\sqrt{\frac{\mu_{N}^{g}(z)}{\lambda(z)}}K_N^{g}(z,w)\sqrt{\frac{\mu_{N}^{g}(w)}{\lambda(w)}}\quad {\rm for}\ g\in\biasc{\varepsilon,\delta,\fC}.
\end{equation}

\begin{lemma}[Kernel under rotation]\label{lem:rotated_kernel}
Suppose $z\in\hC$ and $g\in\biasc{\varepsilon,\delta,\fC}$ for some $\varepsilon,\delta>0$. Recall that $\varphi_{z}^{-1}:\xi\mapsto\frac{\xi+z}{1-\bar{z}\xi}$ is an ${\rm SU}(2)$-M\"obius transform mapping $0$ to $z$. Defining $\wt{g}=g\circ\varphi_{z}^{-1}$, the kernel changes under this M\"obius transform as follows:
\begin{align*} 
\hK_{N}^{g}(\xi,w)&=\hK_{N}^{\wt g}(\varphi_z(\xi),\varphi_z(w)) \Big(\frac{1+\xi\bar{z}}{|1+\xi\bar{z}|}\frac{1+\bar{w}z}{|1+\bar{w}z|}\Big)^{N-1}.
\end{align*}
\end{lemma}

\begin{proof}[Proof of Lemma \ref{lem:rotated_kernel}]
Let $Q_0,Q_1,\dots,Q_{N-1}\in\cP_{N-1}$ be orthonormal polynomials with respect to the measure $\mu_{N}^{\wt g}$. Then, doing change of variables $\xi=\varphi_{z}(w)$ below, noting that $\frac{\rd^2w}{(1+|w|^2)^2}=\frac{\rd^2\xi}{(1+|\xi|^2)^2}$ as $\varphi_{z}^{-1}$ is just a rigid rotation (this can be also easily seen by the Jacobian), we obtain
\begin{align*} 
\delta_{i,j}&=\int_{\C}Q_i(\xi)\bar{Q_j(\xi)}\frac{1}{(1+|\xi|^{2})^{N-1}}e^{\wt g(\xi)}\frac{\rd^2\xi}{(1+|\xi|^2)^2\pi}
\\
&=\int_{\C}Q_i(\varphi_{z}(w))\bar{Q_j(\varphi_{z}(w))}\frac{1}{(1+|\varphi_{z}(w)|^{2})^{N-1}}e^{g(w)}\frac{\rd^2w}{(1+|w|^2)^2\pi}
\\
&=\int_{\C}Q_i(\varphi_{z}(w))\bar{Q_j(\varphi_{z}(w))}\Big(\frac{|1+w\bar{z}|^2}{(1+|z|^2)(1+|w|^2)}\Big)^{N-1} e^{g(w)}\frac{\rd^2w}{(1+|w|^2)^2\pi}
\\
&=\int_{\C}\big(Q_i(\varphi_{z}(w))\frac{(1+w\bar{z})^{N-1}}{(1+|z|^2)^{\frac{N-1}{2}}}\big)\bar{\big(Q_j(\varphi_{z}(w))\frac{(1+w\bar{z})^{N-1}}{(1+|z|^2)^{\frac{N-1}{2}}}\big)}\mu_{N}^{g}(w)\frac{\rd^2w}{\pi}.
\end{align*} 
This means that $Q_i(\varphi_{z}(w))\frac{(1+w\bar{z})^{N-1}}{(1+|z|^2)^{\frac{N-1}{2}}}$ are orthonormal polynomials w.r.t. $\mu_{N}^{g}$. In addition, they are all in $\cP_{N-1}$. Therefore
\begin{align*} 
K_N^{g}(\xi,w)&=\sum_{i=0}^{N-1}Q_i(\varphi_{z}(\xi))\frac{(1+\xi\bar{z})^{N-1}}{(1+|z|^2)^{\frac{N-1}{2}}}\bar{Q_i(\varphi_{z}(w))}\frac{(1+\bar{w}z)^{N-1}}{(1+|z|^2)^{\frac{N-1}{2}}}
\\
&=K_N^{\wt g}(\varphi_{z}(\xi),\varphi_{z}(w))\frac{(1+\xi\bar{z})^{N-1}(1+\bar{w}z)^{N-1}}{(1+|z|^2)^{N-1}}.
\end{align*}
\end{proof} 

The importance of the above lemma lies in the fact that, when kernel approximations are needed, it suffices to establish them on a compact set $\cK\subseteq\C$, since the lemma above allows us to transfer these estimates to anywhere in ${\hC}$.

\subsection{Results}

Our kernel estimates rely on classical tools for weighted Bergman kernels. The bounds on the one-point function in Theorem \ref{thm:final_bds} follow from subharmonicity and the variational principle in Lemma \ref{lem:var_princ}. Theorems \ref{thm:kernel_decay} and \ref{thm:kernel_approx} rely on H\"ormander's $L^2$ estimates for the $\db$ operator \cite{Hor65,Bern10}. The proof of Theorem \ref{thm:kernel_approx} follows the direct approach of \cite{BBS08} to Bergman kernel asymptotics, adapted to weighted polynomial spaces in \cite{AHM10}. The main difference with these works is that the bias has logarithmic singularities, whose number and exponents may depend on $N$.\\

Throughout this section $C\geq1$ denotes a large constant depending only on the compact set $\cK$ and on the constant $D$ in the statements and we always take $\varepsilon\geq C N^{-1/2}(\log N)^{1/2}$. More explicitly, the statements below involving a scale $\varepsilon$ are meant as follows: there exists $C$ (depending only on $\cK\subseteq\C$ and $D>0$) as above such that the statement holds uniformly in $\varepsilon\geq C N^{-1/2}(\log N)^{1/2}$. Moreover, we always take $\delta$, the separation scale of singularities, to be greater than $\varepsilon$. 

\begin{theorem}[Upper bounds for 1-point function]\label{thm:final_bds}
For every compact set $\cK\subset \C$, there exists a constant $C>0$ such that the following hold for all $N\in\N$ and $g\in\biasc{\varepsilon,\delta,\fC}$ satisfying $\fC^2<N\varepsilon^2$ and $\sum_{j}|\gamma_j|<N^{1/2}\delta$:
\begin{align*} 
\hK_{N}^{g}(z,z)\leq\begin{cases} CN, & z\in\cK\setminus\bigcup_{i=1}^{\fn}\ball(\zeta_i,N^{-1/2}),
\\
C\min(N,N^{1-\gamma_i/2}C^{-\gamma_i}|z-\zeta_i|^{-\gamma_i}) , & z\in\cK\cap\ball(\zeta_i,N^{-1/2})\ \text{for an } i \text{ with } \gamma_i\leq 0,
\\
C\min\big(|z-\zeta_i|^{-2},N|z-\zeta_i|^{-\gamma_i}\big), & z\in\cK\cap\ball(\zeta_i,N^{-1/2})\ \text{for an } i \text{ with } \gamma_i> 0.
\end{cases}
\end{align*}
\end{theorem}

Next, we derive a Gaussian bound for the kernel associated with the biased measure whenever the two evaluation points are separated on a mesoscopic scale. The main strength of the following theorem is the weak requirement it imposes on the distance of one of the evaluation points from the singularities: $z$ may approach negative-$\gamma$ singularities arbitrarily closely, and may be exponentially close to positive-$\gamma$ singularities. On the other hand, we require the bias to vanish around the other point $w$. This restriction is harmless for our purpose as the theorem is only used in Section \ref{sec:decoupling} where the bias is supported away from $w$.

\begin{theorem}[Off-diagonal decay]\label{thm:kernel_decay}
For every compact set $\cK\subset\C$ there exist constants $c,C>0$ such that the following holds. For every $N\in\N$, $g\in\biasc{\varepsilon,\delta,\fC}$ satisfying $C(\fC+\sum_{i}|\gamma_i|\log N) \leq N\varepsilon^2$, and for all
$z,w\in\cK$ such that, denoting $r:=\min(\delta,|z-w|)$, $\min_{i:\gamma_i>0}|z-\zeta_i|>e^{-\alpha}$ with $\alpha=Nr^2/C$ and $g\equiv0$ on $\ball(w,r/2)$ we have 
\begin{align*} 
|\hK_N^{g}(z,w)|\leq Ce^{-cNr^2},\quad {\rm if}\ |z-w|>\varepsilon.
\end{align*}
\end{theorem}

Beside the off-diagonal decay, we also establish a fine approximation of the normalized kernel around the diagonal. Given $g\in\biasc{\varepsilon,\delta,\fC}$, our goal is to construct an approximation of $\hK_N^g$, using the kernel  
\begin{equation} \label{Kapprox}
K_N^{g,\#}(z,w):=N(1+z\overline w)^{N-1}e^{-g_w(z)} , \qquad g_w(z) : = g(w)+ \partial g(w)(z-w). 
\end{equation}
Analogous to \eqref{eqn:hat_defn} we define
\begin{align*} 
\hK_N^{g,\#}(z,w)=\sqrt{\frac{\mu_{N}^{g}(z)}{\lambda(z)}}K_N^{g,\#}(z,w)\sqrt{\frac{\mu_{N}^{g}(w)}{\lambda(w)}}.
\end{align*}

\begin{theorem}[Biased kernel approximation]\label{thm:kernel_approx}
For every compact set $\cK$ and constant $D>0$, there exists a constant $C>0$ such that, for every $N\in\N$, $g\in\biasc{\varepsilon,\delta,\fC}$ satisfying $C(\fC+\sum_{i}|\gamma_i|\log N)\leq N\varepsilon^2$, $w\in \cK\setminus\bigcup_{i}\ball(\zeta_i,3\varepsilon)$ and $z\in \ball(w,\varepsilon)$,
\[
\big| \hK_N^{g}(z,w) - \hK_N^{g,\#}(z,w)\big| \leq C\big( N^{-D}+  \|g\|_{\mathcal{C}^2(\ball(w,2\varepsilon))}\big).
\]
\end{theorem}

\subsection{Proof of Theorem \ref{thm:final_bds}}

Theorem \ref{thm:final_bds} follows by combining Lemma \ref{lem:one_point_rough} with Lemma \ref{lem:att_rep_diag} below.

\begin{lemma}\label{lem:one_point_rough}
Suppose $g\in\biasc{\varepsilon,\delta,\fC}$ satisfies $\sum_i|\gamma_i|\leq N$ and $\fC\leq N\varepsilon^2$. Fix an arbitrary compact set $\cK\subseteq\C$. Then
\begin{align*} 
\hK_N^g(z,z)\lesssim_{\cK} \begin{cases}N, &z\in\mathcal{K}\setminus\bigcup_{i:\gamma_i>0}\ball(\zeta_i,N^{-1/2}) \\ \frac{1}{|z-\zeta_i|^2}, &z\in\cK\cap\ball(\zeta_i,N^{-1/2})\text{ with }\gamma_i>0\end{cases}.
\end{align*}
\end{lemma}
\begin{proof}
We consider a weight $\Psi(\xi) = \frac{N+1}{2}\log(1+|\xi|^2)-g(\xi)/2$ and let $A(z)=\max_{\ball(z,r)}(\Delta \Psi)_+$, where $r$ is to be determined later. On $\{\xi\in\C:{\rm dist}(\xi,\cK)<1\}$, in the distribution sense
\begin{align*} 
\Delta\Psi(\xi)=\frac{N+1}{2}\frac{1}{(1+|\xi|^2)^2}-\frac{1}{2}\sum_{i=1}^{\fn}\gamma_i\big(-\frac{\pi}{2}\delta_{\zeta_i}+\frac{1}{2}\frac{1}{(1+|\xi|^2)^2}\big)-\frac{1}{2}\Delta f(\xi)
\\
\lesssim_{\cK} \frac{N}{(1+|\xi|^2)^2}+\frac{\pi}{4}\sum_{i:\gamma_i>0}\gamma_i\delta_{\zeta_{i}}+\frac{\fC}{\varepsilon^2}\lesssim_{\cK} N+\sum_{i:\gamma_i>0}\gamma_i\delta_{\zeta_{i}}.
\end{align*}
where we used $\sum_{i}|\gamma_i|\leq N$ and $|\Delta f|\lesssim \frac{\fC}{\varepsilon^2}\leq N$.

Let $h$ be an analytic function in $\ball(z,r)$, in particular $\log |h|$ is subharmonic. Since  the function $\xi \mapsto  A(z) |\xi-z|^2 -\Psi(\xi) $ is subharmonic in $\ball(z,r)$, by the mean-value inequality:
\begin{equation}\label{logsubharmonic}
\log\big( |h(z)| e^{-\Psi(z)} \big)
\le  \int_{\ball(z,r)} \hspace{-.3cm}  \log\big( |h(\xi)| e^{A(z) |\xi-z|^2 -\Psi(\xi)} \big) \frac{\d^2\xi}{\pi r^2}.
\end{equation}
If $z\in\mathcal{K}\setminus\bigcup_{i:\gamma_i>0}\ball(\zeta_i,N^{-1/2})$, we choose $r=N^{-1/2}/2$ and if $z\in\cK\cap\ball(\zeta_i,N^{-1/2})$ with $\gamma_i>0$, we choose $r=|z-\zeta_i|/2$. This choice yields $A(z)\lesssim_{\cK} N$, as calculated above. We conclude that $A(z) |\xi-z|^2 \lesssim_{\cK} 1$ for $\xi\in \ball(z,r)$  and $e^{-2\Psi(\xi)} = \mu_N^{g}(\xi)$ so that by Jensen's inequality from \eqref{logsubharmonic}, if $h$ is analytic,
\begin{equation}\label{meanineq}
|h(z)|^2  \mu_N^{g}(z) \lesssim_{\cK} \int_{\ball(z,r)} \hspace{-.3cm}  |h(\xi)|^2 \mu_N^{g}(\xi) \, \frac{\d^2\xi}{r^2} .
\end{equation}
We apply \eqref{meanineq} to $h: \xi \mapsto K_N^g(\xi,z)$, using the reproducing property, we obtain 
\[
K_N^g(z,z)^2 \mu_N^{g}(z)  \lesssim_{\cK} \frac{1}{r^2}  \int_\C |K_N^g(\xi,z)|^2 \mu_N^{g}(\xi)\, \frac{\rd^2\xi}{\pi}
= \frac{1}{r^2}K_N^g(z,z). 
\]
Simplifying, we obtain the required inequalities. 
\end{proof}

The following lemma improves the upper bounds for the one-point correlation function near the singularities, reflecting the repulsive ($\gamma_i<0$) or attractive ($\gamma_i>0$) behavior of the singularity in the bias.

\begin{lemma}\label{lem:att_rep_diag} Let $g$ be in $\biasc{\varepsilon,\delta,\fC}$ satisfying $\fC<N^{1/2}\varepsilon$ and $\sum_{j}|\gamma_j|<N^{1/2}\delta$.
Suppose $\gamma_i>0$ for an index $i\in\{1,\dots,\fn\}$. Then uniformly in $z\in \cK\cap\ball(\zeta_i,N^{-1/2})$:
\begin{align}\label{eqn:att_diag}
\hK_{N}^{g}(z,z)\lesssim_{\cK} N|z-\zeta_i|^{-\gamma_i}.
\end{align}
Suppose $\gamma_i\leq 0$. Then, uniformly in $z\in\mathcal{K}\cap \ball(\zeta_i,N^{-1/2})$:
\begin{align}\label{eqn:rep_diag} 
\hK_{N}^{g}(z,z)\lesssim_{\cK} N^{1-\gamma_i/2}|z-\zeta_i|^{-\gamma_i}C^{-\gamma_i}.
\end{align}
\end{lemma}

\begin{proof} Assume $\gamma_i>0$. We drop the $\cK$ from the $\lesssim_{\cK}$ signs for simplicity. Due to Lemma \ref{lem:rotated_kernel}, it suffices to prove
\begin{align*} 
\hK_{N}^{\wt g}(0,0)\lesssim N|\varphi_z(\zeta_i)|^{-\gamma_i}.
\end{align*}
where $\wt g=g\circ\varphi_{z}^{-1}$ is defined as in the lemma. Also note that, given $g=f+\sum_{j}\gamma_j\Phi(\cdot,\zeta_j)$, we have $\wt g:=g\circ \varphi_{z}^{-1}=\wt f+\sum_{j}\gamma_j\Phi(\cdot,\varphi_{z}(\zeta_j))$ where $\wt f:=f\circ \varphi_{z}^{-1}$ and we used the fact that Green's function is invariant under ${\rm SU}(2)$-M\"obius transformations.

Using Lemma \ref{lem:var_princ} and the fact that $\Phi\geq 0$, we get
\begin{align*} 
\hK_{N}^{\wt g}(0,0)\lesssim \max_{Q\in\mathcal{P}_{N-1}\setminus\{0\}}\frac{|Q(0)|^2\mu^{\wt g}_{N}(0)}{\|Q\|^2_{L^2(\mu^{\wt g}_{N})}}\leq \max_{Q\in\mathcal{P}_{N-1}\setminus\{0\}}\frac{|Q(0)|^2\mu^{\wt g}_{N}(0)}{\int_{\ball(0,N^{-1/2})}|Q(w)|^2\mu_{N}^{\wt g-\gamma_i\Phi(\cdot,\varphi_{z}(\zeta_i))}(w) \frac{\rd^2 w}{\pi}}
\end{align*}
Because $|w|\leq N^{-1/2}$, $\|D f\|_{\infty}\lesssim \frac{\fC}{\varepsilon}$, $|\varphi_{z}(\zeta_j)|\gtrsim \delta$ for all $j\neq i$, we have 
\begin{align*} 
\log \mu_{N}^{\wt g-\gamma_i\Phi(\cdot,\varphi_{z}(\zeta_i))}(0)-\log\mu_{N}^{\wt g-\gamma_i\Phi(\cdot,\varphi_{z}(\zeta_i))}(w)=&(N+1)\log(1+|w|^2)
\\
&+\big(\wt f+\sum_{j:j\neq i}\gamma_j\Phi(\cdot,\varphi_{z}(\zeta_j))\big)(0)-\big(\wt f+\sum_{j:j\neq i}\gamma_j\Phi(\cdot,\varphi_{z}(\zeta_j))\big)(w)
\\
=&\OO\big(1+N^{-1/2}\frac{\fC}{\varepsilon}+N^{-1/2}\frac{1}{\delta} \sum_{j}|\gamma_j|\big)=\OO(1)
\end{align*}
So, 
\begin{align*} 
\int_{\ball(0,N^{-1/2})}|Q(w)|^2\mu_{N}^{\wt g-\gamma_i\Phi(\cdot,\varphi_z(\zeta_i))}(w) \frac{\rd^2 w}{\pi}\gtrsim \mu_{N}^{\wt g-\gamma_i\Phi(\cdot,\varphi_z(\zeta_i))}(0)\cdot \int_{\ball(0,N^{-1/2})}|Q(w)|^2 \frac{\rd^2 w}{\pi}.
\end{align*}
As $Q$ is analytic, $|Q|^2$ is subharmonic. Thus, by the mean-value inequality
\begin{align*} 
\frac{N}{\pi}\int_{\ball(0,N^{-1/2})}|Q(w)|^2\rd^2 w \geq |Q(0)|^2.
\end{align*}
Combining these yields
\begin{multline*} 
\hK_{N}^{\wt g}(0,0)\lesssim \max_{Q\in\mathcal{P}_{N-1}\setminus\{0\}}\frac{|Q(0)|^2\mu_{N}^{\wt g}(0)}{N^{-1}|Q(0)|^2\mu_{N}^{\wt g-\gamma_i\Phi(\cdot,\varphi_z(\zeta_i))}(0)}=Ne^{\gamma_i\Phi(0,\varphi_z(\zeta_i))}
\\
=N\Big(\frac{\sqrt{(1+|z|^2)(1+|\zeta_i|^2)}}{|z-\zeta_i|}\Big)^{\gamma_i}\lesssim_{\cK}N|z-\zeta_i|^{-\gamma_i}
\end{multline*}
where we used that $\Phi$ is invariant under $\varphi_z$, that $e^{\Phi(z,w)}=\frac{\sqrt{(1+|z|^2)(1+|w|^2)}}{|z-w|}$, and $0<\gamma_i<2$. This completes the proof of \eqref{eqn:att_diag}. \\

Next we proceed to prove \eqref{eqn:rep_diag} assuming $\gamma_i\leq0$. Define two constants $c_1,c_2$:
\begin{align*} 
c_1=\frac{N^{-1/2}}{2},\ c_2=N^{-1/2}\ {\rm if}\ |\varphi_z(\zeta_i)|\geq 2N^{-1/2};\quad c_1=3N^{-1/2},\ c_2=4N^{-1/2}\ {\rm if}\ |\varphi_z(\zeta_i)|\leq 2N^{-1/2}.
\end{align*}
Again by Lemma \ref{lem:var_princ}:
\begin{align*} 
\hK_{N}^{\wt g}(0,0)&\lesssim\max_{Q\in\mathcal{P}_{N-1}\setminus\{0\}}\frac{|Q(0)|^2\mu_{N}^{\wt g}(0)}{\|Q\|^2_{L^2(\mu_{N}^{\wt g})}}
\\
&\leq \max_{Q\in\mathcal{P}_{N-1}\setminus\{0\}}\frac{|Q(0)|^2\mu_{N}^{\wt g-\gamma_i\Phi(\cdot,\varphi_z(\zeta_i))}(0)e^{\gamma_i\Phi(0,\varphi_z(\zeta_i))}}{\int_{\ball(0,c_2)\setminus\ball(0,c_1)}|Q(w)|^2\mu_{N}^{\wt g-\gamma_i\Phi(\cdot,\varphi_z(\zeta_i))}(w)e^{\gamma_i\Phi(w,\varphi_z(\zeta_i))} \frac{\rd^2 w}{\pi}}
\end{align*}
We have again $\log \mu_{N}^{\wt g-\gamma_i\Phi(\cdot,\varphi_z(\zeta_i))}(w)=\log\mu_{N}^{\wt g-\gamma_i\Phi(\cdot,\varphi_z(\zeta_i))}(0)+\OO(1)$ as $|w|\lesssim N^{-1/2}$. In addition $e^{\gamma_i\Phi(0,\varphi_z(\zeta_i))}=e^{\gamma_i\Phi(z,\zeta_i)}\leq|z-\zeta_i|^{-\gamma_i}$, as $\gamma_i\leq0$ and $\Phi(z,\zeta_i)\geq-\log|z-\zeta_i|$. Moreover, $e^{\gamma_i\Phi(w,\varphi_z(\zeta_i))}\gtrsim (\frac{N^{-1/2}}{2})^{-\gamma_i}$ due to the choice of $c_1$ and $c_2$. Substituting these we obtain
\begin{align*} 
\hK_{N}^{\wt g}(0,0)\lesssim  \max_{Q\in\mathcal{P}_{N-1}\setminus\{0\}}\frac{|Q(0)|^2 |z-\zeta_i|^{-\gamma_i}C^{-\gamma_i}}{\int_{\ball(0,c_2)\setminus\ball(0,c_1)}|Q(w)|^2(N^{1/2})^{\gamma_i} \rd^2 w}.
\end{align*}
By the mean value inequality for subharmonic functions, on the annulus this time
\begin{align*} 
N\int_{\ball(0,c_2)\setminus\ball(0,c_1)}|Q(w)|^2\rd^2 w \gtrsim |Q(0)|^2.
\end{align*}
Substituting this we obtain
\begin{align*} 
\hK_{N}^{g}(z,z)\lesssim  C^{-\gamma_i}|z-\zeta_i|^{-\gamma_i}N^{1-\gamma_i/2}.
\end{align*}
\end{proof}

\begin{lemma}[Variational principle for the diagonal kernel, {\cite[Theorem 9.2]{Simon2008}}]\label{lem:var_princ}  Let $\mu$ be a finite positive measure on $\C$ such that $\int_{\C}|\xi|^{2N-2}\rd\mu(\xi)<\infty$. Then the reproducing kernel of $\mathcal{P}_{N-1}$, the space of polynomials of degree at most $N-1$, in $L^2(\mu)$ is $K_N(z,w)=\sum_{n=0}^{N-1}\frac{P_n(z)\bar{P_n(w)}}{\|P_n\|^2_{L^2(\mu)}}$, where $P_n$ is the monic orthogonal polynomial of degree $n$ with respect to $\mu$, and it satisfies
\begin{align*} 
K_N(z,z)=\max_{Q\in\mathcal{P}_{N-1}\setminus\{0\}}\frac{|Q(z)|^2}{\|Q\|^2_{L^2(\mu)}}
\end{align*}
for all $z\in\C$. The maximum is achieved at $Q(w)=\frac{K_N(w,z)}{K_N(z,z)}$.
\end{lemma}


\subsection{Proof of Theorem \ref{thm:kernel_decay}}

We begin by proving the decay of the unbiased kernel, which follows from its explicit form.

\begin{lemma}\label{lem:decay}
For any compact set $\cK\subset\C$, there exists a constant $c>0$ such that for all $z,w\in\cK$
\begin{align} \label{eqn:decay}
\Big|\frac{1+z\bar{w}}{\sqrt{(1+|z|^2)(1+|w|^2)}}\Big|\leq  e^{-c|z-w|^2}.
\end{align}
In particular, $|\hK_{N}(z,w)|\leq Ne^{-cN|z-w|^2}$ for all $N\geq 2$.
\end{lemma}

\begin{proof} Recall that $\varphi_w:z\mapsto\frac{z-w}{1+z\bar{w}}$ is the special unitary map which maps $w$ to $0$. Hence
\begin{align*} 
\Big|\frac{1+z\bar{w}}{\sqrt{(1+|z|^2)(1+|w|^2)}}\Big|=\frac{1}{\big(1+|\varphi_w(z)|^2\big)^{1/2}}.
\end{align*}
Then, if $|\varphi_w(z)|<1$,
\begin{align*} 
\log\Big|\frac{1+z\bar{w}}{\sqrt{(1+|z|^2)(1+|w|^2)}}\Big|=-\frac{1}{2}\log\big(1+|\varphi_w(z)|^2\big)\leq -\frac{|\varphi_w(z)|^2}{2}+\frac{|\varphi_w(z)|^4}{4}\leq -\frac{|\varphi_w(z)|^2}{4}.
\end{align*}
Thus,
\begin{align} \label{eqn:first_decay}
\Big|\frac{1+z\bar{w}}{\sqrt{(1+|z|^2)(1+|w|^2)}}\Big|\leq \begin{cases} e^{-\frac{1}{4}|\varphi_w(z)|^2}, & |\varphi_w(z)|<1, \\ \frac{1}{\big(1+|\varphi_w(z)|^2\big)^{1/2}}, & |\varphi_w(z)|\geq 1.\end{cases}
\end{align}

Furthermore, note that there exists a constant $c>0$ depending only on the compact set $\mathcal{K}\subset\C$ such that for every $z,w\in\cK$
\begin{align*} 
c\cdot|z-w|\leq \frac{|z-w|}{\sqrt{(1+|z|^2)(1+|w|^2)}} \leq |\varphi_w(z)|.
\end{align*}
On the other hand, if $|z-w|\leq 1/2$, then
\begin{align*} 
|1+z\bar{w}|^2=(1+|z|^2)(1+|w|^2)-|z-w|^2\geq \frac{3}{4}
\end{align*}
which yields
\begin{align*} 
|z-w|\geq \frac{1}{2}|\varphi_w(z)|.
\end{align*}
Therefore, there exists a positive constant $c$ depending only on $\cK$ such that for all $z,w\in\cK$ with $|z-w|\leq1/2$ we have $|\varphi_w(z)|\leq 1$ and so
\begin{align*} 
\Big|\frac{1+z\bar{w}}{\sqrt{(1+|z|^2)(1+|w|^2)}}\Big|\leq  e^{-c|z-w|^2}
\end{align*}
And if $|z-w|\geq1/2$, substituting $|\varphi_{w}(z)|\geq c|z-w|$ into \eqref{eqn:first_decay} and using $z,w\in\cK$ we have
\begin{align*} 
\Big|\frac{1+z\bar{w}}{\sqrt{(1+|z|^2)(1+|w|^2)}}\Big|\leq  e^{-c|z-w|^2}
\end{align*}
for some small $c>0$ depending only on $\cK$.
\end{proof}

\medskip

Next, we move to the proof of the kernel decay for the biased kernel. We denote by $\Pi_N^{g}$ the corresponding orthogonal projection $L^2(\C,\mu_N^{g})\to \mathcal{P}_{N-1}$:
\begin{align} \label{eqn:proj}
\Pi_N^{g} f (z) =  \int_{\C} K_N^g(z,w) f(w) \mu_N^{g}(w) \frac{\d^2 w}{\pi}. 
\end{align}
The following lemma provides an upper bound to a function's distance to its projection in the associated associated $L^2$ metric.

\begin{lemma}\label{lem:Hormander}
Let $u \in \mathcal{C}^1(\C\to\C)$ be supported in a compact set $\cK\subset\C$. Suppose $g\in\biasc{\varepsilon,\delta,\fC}$ with $\varepsilon,\delta>0$ and $\sum_i|\gamma_i|\leq N$. Denote $d=\min(1,{\rm dist}(\supp(\partialbar u),\{\zeta_1,\dots,\zeta_{\fn}\}))$; if there is no singularity in $g$, set $d=1$. Then, there exists a constant $C>0$ depending only on $\cK$ such that
\begin{align*} 
\left\|\Pi_N^g(u)-u\right\|_{L^2(\mu_N^g)} \leq C \frac{e^{\fC+(C+\log 1/d)\sum_{i}|\gamma_i|}}{N^{1/2}} \Big(\int_{\C} |\db u(\xi)|^2  \rd\mu_N^{g}(\xi)\Big)^{1/2}
\end{align*}
\end{lemma}

\begin{proof}
We use H\"ormander's inequality for the $\db$ operator \cite{Hor65}, see \cite[Lecture 1]{Bern10} for the case of one complex variable, in the following form. Let ${\rm q}:\C\to\R\cup\{+\infty\}$ be such that $-\Delta{\rm q} \geq -\frac{N}{2(1+|\cdot|^2)^2}$ on $\C$ in a weak sense, $e^{\rm q} \in L^1_{\rm loc}$ and ${\rm q}$ is bounded at $\infty$, then for any $u \in \mathcal{C}^1_0(\C\to\C)$, i.e. continuously differentiable and compactly supported: 
\begin{align}\label{Hormander}
\left\| \Pi_N^{\rm q}(u)- u \right\|_{L^2(\mu_N^{\rm q})} \lesssim \sqrt{\frac1N \int_{\C} |\db u(\xi)|^2  (1+|\xi|^2)^2 \rd\mu_N^{\rm q}(\xi)} .
\end{align}
This is a consequence of the fact that the weight $-\Delta \log \mu_N^{\rm q} = \frac{N+1}{(1+|\cdot|^2)^2}-\Delta{\rm q}\geq\frac{N}{2(1+|\cdot|^2)^2}$ and the functions in $L^2(\mu_N^{\rm q})$ which are in the kernel of the $\db$ operator are in $\mathcal{P}_{N-1}$ (analytic polynomials of degree $<N$) so that $v = u-  \Pi_N^{\rm q}(u)$ is the minimal solution in $L^2(\mu_N^{\rm q})$ of the equation $\db v = \db u$. 

\medskip

The perturbation $g\in\biasc{\varepsilon,\delta,\fC}$ does not satisfy the assumptions to apply \eqref{Hormander}, but we can modify it. We define $\q=\sum_{i:\gamma_i>0}\gamma_i\Phi(\cdot,\zeta_i)$ so that $-\Delta \q=\sum_{i:\gamma_i>0}\gamma_i\big(\frac{\pi}{2}\delta_{\zeta_{i}}-\frac{1}{2(1+|\cdot|^2)^2}\big)\geq -\frac{N}{2(1+|\cdot|^2)^2}$ in the distribution sense, as $\sum_i|\gamma_i|\leq N$, and $\q$ is bounded at $\infty$. Recall that the Green function $\Phi(\cdot,\zeta) \ge 0$ by \eqref{G3}, so that
\begin{align*} 
g\leq\sum_{i:\gamma_i>0}\gamma_i\Phi(\cdot,\zeta_i)+f+\sum_{i}|\gamma_i|=\q+f+\sum_{i}|\gamma_i| .
\end{align*}

Thus, for any function $u\in\mathcal{C}^1_0(\C\to\C)$, using the variational characterization of $\Pi_N^g$,  since $\Pi_N^\q(u) \in \mathcal{P}_{N-1}$, one has 
\begin{align*} 
\left\|\Pi_N^g(u)-u\right\|_{L^2(\mu_N^g)} \le \left\|\Pi_N^\q(u)-u\right\|_{L^2(\mu_N^g)}.
\end{align*}
Then, if $u$ is supported in $\mathcal{K}$, using that the weights $\mu_N^g \le \mu_N^\q e^{\fC+\sum_{i}|\gamma_i|}$ on $\C$, the inequality \eqref{Hormander}, and $(1+|\xi|^2)^2\lesssim_{\cK}1$ on $\supp(u)$, we obtain
\begin{align*} 
\left\|\Pi_N^g(u)-u\right\|_{L^2(\mu_N^g)} \lesssim_{\cK} \sqrt{\frac{e^{\fC+\sum_{i}|\gamma_i|}}N \int_{\C} |\db u(\xi)|^2  \rd\mu_N^{\rm q}(\xi)} .
\end{align*}
Defining $d=\min(1,{\rm dist}(\supp(\partialbar u),\{\zeta_1,\dots,\zeta_{\fn}\}))$, we have $\Phi(\xi,\zeta_i)\leq C_{\cK}+\log 1/d$ for $\xi\in\supp(\partialbar u)$, so that for such $\xi$
\begin{multline*} 
\q(\xi)=\sum_{i:\gamma_i>0}\gamma_i(\Phi(\xi,\zeta_i)-\frac{1}{2})+\frac{1}{2}\sum_{i:\gamma_i>0}\gamma_i\leq \sum_{i}\gamma_i(\Phi(\xi,\zeta_i)-\frac{1}{2})+(C_{\cK}+\log 1/d)\sum_{i}|\gamma_i|
\\
\leq g(\xi) +(C_{\cK}+\log 1/d)\sum_{i}|\gamma_i|+\fC
\end{multline*}
which yields
\begin{align*}
\left\|\Pi_N^g(u)-u\right\|_{L^2(\mu_N^g)} \lesssim_{\cK} \frac{e^{\fC+(C_{\cK}+\log 1/d)\sum_{i}|\gamma_i|}}{N^{1/2}} \Big(\int_{\C} |\db u(\xi)|^2  \rd\mu_N^{g}(\xi)\Big)^{1/2}
\end{align*}
whenever $u \in \mathcal{C}^1_0(\C\to\C)$ is supported in $\cK$ and $g\in\biasc{\varepsilon,\delta,\fC}$ for an $\varepsilon>0$.
\end{proof}

\bigskip

\begin{proof}[Proof of Theorem \ref{thm:kernel_decay}]
Fix arbitrary $z$ and $w$ in the given domains. Define $r=\min(|z-w|,\delta)$. We take a bump function $\chi_w$ supported in $\ball(w,r/4)$, so that $g\equiv 0$ on $\supp(\chi_w)$. This way, we make sure that for all $\xi\in\supp(\chi_{w})$, $|\xi-z|>r/4$ and $\min_{i}|\xi-\zeta_i|\geq r/4$.

The proof follows two main steps: 1) Showing that the kernel is close to projection of its local part; 2) Showing that the projection of the local function is small when evaluated away from the function's support.
\smallskip

\noindent \textit{Part I:} Denote $K_{N,w}(\xi):=K_N(\xi,w)=N(1+\xi\bar{w})^{N-1}$. Using $\mu_N^g=\mu_N$ on $\supp(\chi_w)$,
\begin{align*} 
\Pi_{N}^{g}(\chi_{w}K_{N,w})(z)=\int_{\C}K_N^{g}(z,\xi)\chi_{w}(\xi)\frac{N(1+\xi\bar{w})^{N-1}}{(1+|\xi|^2)^{N+1}}\frac{\rd^2\xi}{\pi}.
\end{align*}
Denoting $a(\xi)=\frac{(1+\xi\bar{w})^{N}}{(1+|\xi|^2)^{N}}$ and $b(\xi)=K_N^{g}(z,\xi)\chi_{w}(\xi)$ the above expression can be written as
\begin{align*} 
\int_{\C}&\frac{\partial a(\xi)\cdot b(\xi)}{\bar{w-\xi}}\frac{\rd^2\xi}{\pi}=K_N^{g}(z,w)-\int_{\C}\frac{\partial b(\xi)\cdot a(\xi)}{\bar{w-\xi}}\frac{\rd^2\xi}{\pi}
\\
&=K_N^{g}(z,w)+\OO_{\cK}\Big(r^{-2}\int_{\supp(\partial\chi_w)}|K_N^{g}(z,\xi)|\frac{|1+\xi\bar{w}|^{N}}{(1+|\xi|^2)^{N}}\rd^2\xi\Big)
\\
&=K_N^{g}(z,w)+\frac{1}{\sqrt{\mu_{N}^{g}(z)\mu_{N}^{g}(w)}}\OO_{\cK}\Big(r^{-2}\int_{\supp(\partial\chi_w)}\sqrt{\hK_N^{g}(z,z)\hK_N^{g}(\xi,\xi)}\frac{|1+\xi\bar{w}|^{N}}{(1+|\xi|^2)^{N/2}(1+|w|^2)^{N/2}}\rd^2\xi\Big)
\\
&=K_N^{g}(z,w)+\frac{1}{\sqrt{\mu_{N}^{g}(z)\mu_{N}^{g}(w)}}\OO_{\cK}\Big(e^{-cNr^2}\Big)
\end{align*}
for some $c$ depending on $\mathcal{K}$, where we used Green's theorem in the first equality; Cauchy-Schwarz inequality in the third; and $\hK_{N}^{g}(z,z)\lesssim Ne^{2\alpha}$ by Lemma \ref{lem:one_point_rough} as $|z-\zeta_i|\geq e^{-\alpha}$, $\hK_N^{g}(\xi,\xi)\lesssim N$ by Lemma \ref{lem:one_point_rough}, $g(w)=g(\xi)=0$, and $\xi$ is mesoscopically away from $\zeta_i$'s, and the decay in \eqref{eqn:decay} in the fourth. Thus
\begin{align*} 
\Big|\Pi_{N}^{g}(\chi_{w}K_{N,w})(z)-K_{N}^{g}(z,w)\Big|\sqrt{\mu_{N}^{g}(z)\mu_{N}^{g}(w)}=\OO(e^{-cNr^2}).
\end{align*}

\smallskip

\noindent \textit{Part II:} Next, we continue with bounding $\Pi_{N}^{g}(\chi_{w}K_{N,w})(z)$. Because the logarithm is a harmonic function away from the singularities and $\fC/\varepsilon^2\leq N/C$, the function $\xi\mapsto N^2|z-\xi|^2-(N+1)\log(1+|\xi|^2)+g(\xi)$ is subharmonic in $\ball(z,e^{-2\alpha})$. In addition, $\Pi_{N}^{g}(\chi_{w}K_{N,w})$ is analytic, so, by the mean value and Jensen's inequalities
\begin{align*} 
\log\Big(\big|\Pi_{N}^{g}(\chi_{w}K_{N,w})(z)\big|^2\mu_{N}^{g}(z)\Big)&\leq \int_{\ball(z,e^{-2\alpha})}\log\Big(\big|\Pi_{N}^{g}(\chi_{w}K_{N,w})(\xi)\big|^2e^{N^{2}|z-\xi|^2}\mu_{N}^{g}(\xi)\Big)e^{4\alpha}\frac{\rd^2\xi}{\pi}
\\
&\leq \log\Big(\int_{\ball(z,e^{-2\alpha})}\big|\Pi_{N}^{g}(\chi_{w}K_{N,w})(\xi)\big|^2e^{N^{2}|z-\xi|^2}\mu_{N}^{g}(\xi)e^{4\alpha}\frac{\rd^2\xi}{\pi}\Big).
\end{align*}
Therefore
\begin{align*}
\big|\Pi_{N}^{g}(\chi_{w}K_{N,w})(z)\big|^2\mu_{N}^{g}(z)&\lesssim e^{4\alpha} \int_{\ball(z,e^{-2\alpha})}\big|\Pi_{N}^{g}(\chi_{w}K_{N,w})(\xi)-\chi_{w}(\xi)K_{N,w}(\xi)\big|^2\rd\mu_{N}^{g}(\xi)
\\
&\leq e^{4\alpha}\left\|\Pi_{N}^{g}(\chi_{w}K_{N,w})-\chi_{w}K_{N,w}\right\|_{L^2(\mu_{N}^{g})}^2.
\end{align*}
where we used $\ball(z,e^{-2\alpha})\cap\supp(\chi_{w})=\emptyset$ in the first inequality which is where the separation between $z$ and $w$ plays a role. Substituting $u=\chi_{w}K_{N,w}$ in Lemma \ref{lem:Hormander}, and using the fact that $\partialbar(\chi_{w}K_{N,w})=K_{N,w}\cdot\partialbar\chi_{w}$ is supported $r/4$ away from the singularities $\zeta_i$'s, we obtain
\begin{align*} 
\left\|\Pi_{N}^{g}(\chi_{w}K_{N,w})-\chi_{w}K_{N,w}\,\right\|_{L^2(\mu_{N}^{g})}^2\lesssim_{\cK} \frac{e^{2\fC+(C_{\cK}+\log N)\sum_{i}|\gamma_i|}}{N}\int_{\C}|\bar{\partial}\chi_{w}(\xi)|^2|K_{N,w}(\xi)|^2\rd\mu_{N}^{g}(\xi)
\end{align*}
Combining these yields
\begin{multline*} 
\big|\Pi_{N}^{g}(\chi_{w}K_{N,w})(z)\big|^2\mu_{N}^{g}(z)\lesssim_{\cK} e^{4\alpha+2\fC+(C_{\cK}+\log N)\sum_{i}|\gamma_i|}\int_{\supp(\bar\partial\chi_{w})}|K_{N}(\xi,w)|^2\rd\mu_{N}^{g}(\xi)
\\
\lesssim_{\cK} \frac{e^{4\alpha+2\fC+(C_{\cK}+\log N)\sum_{i}|\gamma_i|}}{\mu_{N}^{g}(w)}\int_{\supp(\bar\partial\chi_{w})}|\hK_{N}(\xi,w)|^2\rd^2\xi
\lesssim_{\cK} \frac{e^{-cNr^2}}{\mu_{N}^{g}(w)}
\end{multline*}
where we used $\alpha+\fC+\log N\sum|\gamma_i|\leq Nr^2/C$, the decay in \eqref{eqn:decay}, and $g(w)=g(\xi)=0$; which completes the proof.
\end{proof}

\subsection{Proof of Theorem \ref{thm:kernel_approx}}

In terms of the kernel \eqref{Kapprox}, we define the operator acting on functions $h\in\mathcal{C}_0(\C)$:
\begin{align} \label{eqn:proj2}
\Pi_N^{g,\#} h\,(w) =  \int \overline{K_N^{g,\#}(\xi,w)} h(\xi) \,\rd\mu_N^{g}(\xi), \qquad w\in \C. 
\end{align}

The proof of Theorem \ref{thm:kernel_approx} relies on two lemmas. Let $\chi_w$ be a cutoff for $\ball(w,\varepsilon)$ for $\varepsilon$ to be determined in the statements below, i.e. $\chi_w = \chi(\tfrac{\cdot-w}{\varepsilon})$ where $\chi:\C\to[0,1]$ is a smooth radial function such that $\1_{\frac{3}{2}\D}\le \chi \le \1_{2\D}$.

\begin{lemma} \label{lem:analytic} Let $\cK\subset\C$ be a compact set and $D>0$ be a constant. There exists a large constant $C>0$ depending only on $\cK$ and $D>0$ such that uniformly in $g\in\biasc{\varepsilon,\delta,\fC}$ satisfying $C(\fC+\sum_{i}|\gamma_i|)\leq N\varepsilon^2$, $w\in\cK\setminus \bigcup_{i}\ball(\zeta_i,3\varepsilon)$, and function $h$ analytic in $\ball(w,2\varepsilon)$ we have
\[
\,\Pi_N^{g,\#} (h\chi_w) (w)=h(w)+\OO_{\cK}\Big( \big(N^{-D}+ \|g\|_{\mathcal{C}^2(\ball(w,2\varepsilon))}\big)\frac{\|h\|_{L^2(\mu_N^{g})}}{\sqrt{N \mu_N^{g}(w)}}\Big). 
\]
\end{lemma}

\begin{proof}[Proof of Lemma~\ref{lem:analytic}] Fix a compact set $\cK\subset\C$ and $w\in\cK\setminus \bigcup_{i}\ball(\zeta_i,3\varepsilon)$.

Since $\partial_\xi(g(\xi)-g_w(\xi)) = \partial g(\xi)- \partial g(w)$, we have
\[\begin{aligned}
\frac{-\partial_\xi}{\overline{\xi-w}}\log\bigg(\frac{(1+\xi\overline w)^Ne^{g(\xi)-g_w(\xi)}}{(1+|\xi|^2)^{N}}\bigg) 
= \underbrace{\frac{N}{\overline{\xi-w}} \bigg( \frac{\overline \xi}{1+|\xi|^2}-\frac{\overline w}{1+\xi\overline w} \bigg)}_{=\tfrac{N}{(1+|\xi|^2)(1+\xi\overline w)}} - \frac{\partial g(\xi)- \partial g(w)}{\overline{\xi-w}} .
\end{aligned}\]
Then, by \eqref{Kapprox}, we obtain the exact formula
\begin{equation} \label{Cauchy}
K_N^{g,\#}(\xi,w)\mu_N^{g}(\xi) 
=\frac{-\partial_\xi}{\overline{\xi-w}}\bigg(\frac{(1+\xi\overline w)^Ne^{g(\xi)-g_w(\xi)}}{(1+|\xi|^2)^{N}}\bigg) 
+ \frac{\partial g(\xi)- \partial g(w)}{\overline{\xi-w}}  \frac{(1+\xi\overline w)^Ne^{g(\xi)-g_w(\xi)}}{(1+|\xi|^2)^{N}} .
\end{equation}
Observe that
\[
\left|\frac{(1+\xi\overline w)^Ne^{g(\xi)-g_w(\xi)}}{(1+|\xi|^2)^{N}} \right|^2
= e^{\Re\{g(\xi)+g(w)-2g_w(\xi)\}} 
\Big|\frac{1+\xi \bar{w}}{\sqrt{(1+|\xi|^2)(1+|w|^2)}}\Big|^{2N}\frac{\mu^{g}_{N}(\xi)(1+|\xi|^2)}{\mu^{g}_{N}(w)(1+|w|^2)}.
\]
If $\xi \in \ball(w,2\varepsilon)$, $e^{\Re\{g(\xi)/2+g(w)/2-g_w(\xi)\}} \le  e^{\|g\|_{\mathcal{C}^2(\ball(w,2\varepsilon))}|\xi-w|^2}$ and substituting the condition $\fC+\sum_{i}|\gamma_i|\leq N\varepsilon^2/C$ into \eqref{eqn:derivative_g_upper2}, we have $\|g\|_{\mathcal{C}^2(\ball(w,2\varepsilon))}\leq N/C$. Thus, by Lemma \ref{lem:decay}:
\begin{equation} \label{Kapproxbd}
\left|\frac{(1+\xi\overline w)^Ne^{g(\xi)-g_w(\xi)}}{(1+|\xi|^2)^{N}} \right| 
\lesssim e^{-{\rm c} N |w-\xi|^2 } \sqrt{\frac{\mu_N^{g}(\xi)}{\mu_N^{g}(w)}}.
\end{equation}

Then, for the error term in \eqref{Cauchy}, using  Cauchy-Schwarz, we can bound
\begin{multline}
\bigg| \int \frac{\partial g(\xi)- \partial g(w)}{\overline{\xi-w}}\frac{(1+\xi\overline w)^N}{(1+|\xi|^2)^{N}}   e^{g(\xi)-g_w(\xi)}  \chi_w(\xi) h(\xi)  \frac{\d^2\xi}{\pi}  \bigg|^2 
\lesssim  \|g\|_{\mathcal{C}^2(\ball(w,2\varepsilon))}^2 \underbrace{\bigg( \int_{\C} e^{-{\rm c} N |w-\xi|^2 }\d^2\xi \bigg)}_{=\OO(N^{-1})}
\frac{\|h\|_{L^2(\mu_N^{g})}^2}{\mu_N^{g}(w)} 
\label{err1}
\end{multline}
One can also replace $\|h\|_{L^2(\mu_{N}^{g})}$ by $\|h\chi_w\|_{L^2(\mu_N^{g})}$ if needed.
\\

Then, for the main term in \eqref{Cauchy}, by Cauchy formula, because $h$ is analytic in $\ball(w,2\varepsilon)$, we obtain
\begin{align*}\notag
\Pi_N^{g,\#} (h\chi_w) (w)  & =  \int \frac{-\overline\partial_\xi}{\xi-w}\bigg(\frac{(1+w\overline \xi)^Ne^{g(\xi)-\overline{g_w(\xi)}}}{(1+|\xi|^2)^{N}}h(\xi)\bigg) \chi_w(\xi)  \frac{\d^2\xi}{\pi} + \OO(\|g\|_{\mathcal{C}^2(\ball(w,2\varepsilon))} \frac{\|h\|_{L^2(\mu_N^{g})}}{\sqrt{N\mu_N^{g}(w)}} )
\\
&= h(w) + \int \frac{\overline\partial_\xi \chi_w(\xi)}{\xi-w} \frac{(1+w\overline \xi)^N}{(1+|\xi|^2)^{N}}  e^{g(\xi)-\bar{g_w(\xi)}}  h(\xi)  \frac{\d^2\xi}{\pi} +\OO(\|g\|_{\mathcal{C}^2(\ball(w,2\varepsilon))} \frac{\|h\|_{L^2(\mu_N^{g})}}{\sqrt{N\mu_N^{g}(w)}} ).
\end{align*}
The new error term can be treated proceeding as in \eqref{err1}.
Using that $\overline\partial_\xi \chi_w(\xi) =0$ on $\ball(w,\varepsilon)$, we can bound
\[
\bigg|\int \frac{\overline\partial_\xi \chi_w(\xi)}{\xi-w} \frac{(1+w\overline \xi)^N}{(1+|\xi|^2)^{N}}  e^{g(\xi)-\bar{g_w(\xi)}}  h(\xi) \d^2\xi \bigg|^2 \lesssim \varepsilon^{-4}
\underbrace{\bigg( \int_{\ball(w,\varepsilon)^{\rm c}} \hspace{-.5cm}e^{-{\rm c} N |w-\xi|^2 }\d^2\xi \bigg)}_{\OO(N^{-1}e^{-{\rm c}N \varepsilon^2})}
\frac{\|h\|_{L^2(\mu_N^{g})}^2}{\mu_N^{g}(w)}
\]
In particular, for any $D>0$, given that $C$ in $\varepsilon \geq  C N^{-1/2}(\log N)^{1/2}$ is chosen to be sufficiently large depending on $c$, we have $\varepsilon^{-4}e^{-cN\varepsilon^2}\ll N^{-D}$. This completes the proof. 
\end{proof}

\begin{lemma} \label{lem:min}
Let $\cK\subset\C$ be a compact set and $D>0$ be a constant. There exists a large constant $C>0$ depending on $\cK$ and $D$ such that uniformly in $g\in\biasc{\varepsilon,\delta,\fC}$ satisfying $C(\fC+\sum_{i}|\gamma_i|\log N)\leq N\varepsilon^2$, $w\in\cK\setminus \bigcup_{i}\ball(\zeta_i,3\varepsilon)$, and $z\in\ball(w,\varepsilon)$ we have
\[
\Pi_N^g(\chi_w K_{N,w}^{g,\#})(z) = K_N^{g,\#}(z,w) +\OO_{\cK}\Big( N^{-D} / \sqrt{\mu_N^{ g}(z)\mu_N^{g}(w)} \Big).
\]
\end{lemma}

\begin{proof}[Proof of Lemma~\ref{lem:min}] Fix a compact set $\cK\subset\C$, $w\in\cK\setminus \bigcup_{i}\ball(\zeta_i,3\varepsilon)$, and $z\in\ball(w,\varepsilon)$. We use Lemma \ref{lem:Hormander} taking $ u = K_{N,w}^{g,\#}\cdot\chi_w$ where $K_{N,w}^{g,\#}:=K_N^{g,\#}(\cdot,w)$. Since $K_{N,w}^{g,\#}$ is analytic and $\supp(\chi_{w})$ is $\varepsilon$ far from the singularities, it yields
\begin{align*}
\left\|\Pi_N^g(\chi_wK_{N,w}^{g,\#})-\chi_wK_{N,w}^{g,\#}\right\|_{L^2(\mu_N^g)} \lesssim \frac{e^{\fC+\log N\sum_{i}|\gamma_i|}}{N^{1/2}} \Big(\int_{\C}|K_{N,w}^{g,\#}(\xi)|^2 |\db \chi_{w}(\xi)|^2  \rd\mu_N^{g}(\xi)\Big)^{1/2}.
\end{align*}
On the other hand, similarly to \eqref{Kapproxbd}, using $e^{\Re\{g(\xi)/2+g(w)/2-g_w(\xi)\}} \leq  e^{\|g\|_{\mathcal{C}^2(\ball(w,2\varepsilon))}|\xi-w|^2}$ with $\|g\|_{\mathcal{C}^2(\ball(w,2\varepsilon))}\leq N/C$, and Lemma \ref{lem:decay}
\[
|K_N^{g,\#}(\xi,w)|^2 \mu_N^{g}(\xi) \mu_N^{g}(w) \lesssim e^{-{\rm c} N |w-\xi|^2 }, \quad {\rm for}\ |\xi-w|>\varepsilon
\]
given that $\varepsilon\geq CN^{-1/2}(\log N)^{1/2}$ for a sufficiently large constant $C$ depending on $\cK$.

Since $\db\chi_w$ vanishes on $\ball(w,\varepsilon)$, we obtain
\[
\left\|
\Pi_N^g(\chi_w K_{N,w}^{g,\#})-\chi_w K_{N,w}^{g,\#}
\right\|_{L^2(\mu_N^g)} \lesssim  e^{\fC+\log N\sum_{i}|\gamma_i|} e^{-{\rm c} N \varepsilon^2} /
\sqrt{ \mu_N^{g}(w)}.
\]
Using the condition $\fC+\log N\sum_{i}|\gamma_i|\leq N\varepsilon^2/C$, and the inequality \eqref{meanineq} (with $r=N^{-1/2}$) applied to the function $\Pi_N^g(\chi_w K_{N,w}^{g,\#})-\chi_w K_{N,w}^{g,\#}$ which is analytic in $\ball(z,N^{-1/2})$, we conclude that
\begin{align*}
\big|\Pi_N^g(\chi_w K_{N,w}^{g,\#})(z) -K_N^{g,\#}(z,w) \big|
&\lesssim  \left\|\Pi_N^g(\chi_w K_{N,w}^{g,\#})-\chi_w K_{N,w}^{g,\#} \right\|_{L^2(\mu_N^g)} \sqrt{N/\mu_N^{g}(z)} \\
&\lesssim N^{-D} /\sqrt{\mu_N^{g}(z)\mu_N^{g}(w)}. \qedhere 
\end{align*}
\end{proof}

\begin{proof}[Proof of Theorem \ref{thm:kernel_approx}]
Fix $w\in \cK\setminus\bigcup_{i}\ball(\zeta_i,3\varepsilon)$ and $z\in \ball(w,\varepsilon)$ arbitrarily. Let $h =  K_{N,z}^{g} : \xi \mapsto K_N^{g}(\xi,z)$. 
Using the reproducing property one has $\|h\|_{L^2(\mu_N^{g})}^2 = K_N^{g}(z,z) $ so that by Lemma \ref{lem:one_point_rough},
\(
\|h\|_{L^2(\mu_N^{g})} \lesssim   \sqrt{N/\mu_N^{g}(z)} .
\)
Hence, applying Lemma~\ref{lem:analytic}, we obtain
\begin{align} \label{Pibd}
\Pi_N^{g,\#} (K_{N,z}^{g}\chi_w) (w)  = K_N^{g}(w,z) 
+\OO\bigg(\frac{N^{-D}+\|g\|_{\mathcal{C}^2(\ball(w,2\varepsilon))} }{\sqrt{\mu_N^{g}(w)\mu_N^{g}(z)}} \bigg) .
\end{align}
Then, using that the kernel $K_N^g$ is Hermitian and substituting the definitions \eqref{eqn:proj} and \eqref{eqn:proj2}: for $z,w \in\C$, 
\[
\overline{\Pi_N^g(\chi_wK_{N,w}^{g,\#})}(z)
=\int \overline{K_N^{g,\#}(\xi,w)} K_N^g(\xi,z) \mu_N^{g}(\xi) \chi_w(\xi)\frac{\d^2\xi}{\pi}
= \Pi_N^{g,\#} (K_{N,z}^{g}\chi_w) (w) 
\]
Thus, combining \eqref{Pibd} and Lemma~\ref{lem:min} (whose error term is negligible), we conclude that 
\[
K_N^{g}(z,w) =  K_N^{g,\#}(z,w)  +\OO\bigg(\frac{N^{-D}+\|g\|_{\mathcal{C}^2(\ball(w,2\varepsilon))} }{\sqrt{\mu_N^{g}(w)\mu_N^{g}(z)}} \bigg) . \qedhere
\]
\end{proof}

\bigskip

\section{Loop equation error estimates away from the singularities}\label{sec:loop}

The goal of this section is Proposition \ref{prop:localization}, which reduces the Laplace transform of $L_N(h+\sum_{i}\gamma_iG_{\SS}(\cdot,v_i))$ to that of its localized part around the singularities. Compared to \cite{BDHK25}, we interpolate only in the part supported away from the singularities, where the biased kernel is well approximated. Together with the separation of scales $\theta\ll\eta\ll\delta$ in Proposition \ref{prop:localization}, this simplifies the error estimates for the loop equation, in particular of the anisotropy term $A$ in \eqref{Ward2}.\\

For a bias function $g$ on $\C$, let $\rho_{N,1}^{g}(z)=\hK_N^{g}(z,z)$ and $\rho_{N,2}^{g}(z,w)=\hK_N^{g}(z,z)\hK_N^{g}(w,w)-|\hK_N^{g}(z,w)|^2$ denote the 1- and 2- point correlation functions with respect to $\rd\lambda$. We define
\begin{align*} 
\rho_{N,1}^{g,\star}(z)=\rho_{N,1}^{g}(z)-N\quad{\rm and}\quad \rho_{N,2}^{g,\star}(z,w)=|\hK_N^{g}(z,w)|^2.
\end{align*}

We fix a large compact set $\cK\subseteq\C$ around the origin. Given a bias function on $\C$ with singularities $\zeta_i$'s, we define for any $\eta>0$
\begin{align*}
\cD_{\eta}=\cK\setminus\bigcup_{i=1}^{\fn}\ball(\zeta_i,\eta), \quad \Gamma_{\eta}:=\big\{z\in\C:\min_{i}|\fu(z)-\fu(\zeta_i)|_{\R^3}\geq\eta\big\}
\end{align*}

We collect all the kernel estimates that are used in the process of applying the loop equation away from the singularities and obtaining the Laplace transform of isolated local linear statistics (see Proposition \ref{prop:localization}).

\begin{lemma}\label{lem:used_kernel_props}
There exists an absolute constant $C>0$ such that for all $g\in\biasc{\eta,\delta,\fC}$ satisfying $\delta\gg\eta\gg\theta:=N^{-1/2}(\log N)^{1/2}$, $\fn\in\mathbb{Z}^{+}$, and $(\fm\log N)^2\leq N\eta^2$ with $\fm$ as in \eqref{eqn:fm}, we have
\begin{gather}
\sup_{z\in\cD_{\eta}}|\rho_{N,1}^{g,\star}(z)|=\OO\left(\frac{\fm}{\eta^2}\right), \label{eqn:1pt_far}
\\
\int_{\Gamma_{\eta}}|\rho_{N,1}^{g,\star}(z)|\rd\lambda(z)=\OO\left(\fm\right), \label{eqn:1pt_far_int}
\\
\int_{\C}|\rho_{N,1}^{g,\star}(z)|\rd\lambda(z)=\OO\Big(\fn\fm+\fn \log N+\sum_{i:\gamma_i>0}\frac{\log N}{2-\gamma_i}\Big), \label{eqn:1pt_int}
\\
\rho_{N,2}^{g,\star}(z,w)=\frac{N^2}{(1+|\varphi_w(z)|^2)^{N-1}}+ \OO\Big(\frac{\fm}{\eta^2}Ne^{-cN|z-w|^2}+\frac{\fm^2}{\eta^4}\Big),\quad \forall z,w\in \cD_{\eta} \ {\rm with}\ |z-w|\leq C\theta, \label{eqn:2pt_near}
\\
\int_{\C\setminus\ball(z,C\theta)}\rho_{N,2}^{g,\star}(z,w)\rd\lambda(w)=\OO\Big(\frac{\fm}{\eta^2}\Big), \quad \forall z\in \cD_{\eta}. \label{eqn:2pt_far}
\end{gather}
\end{lemma}

\begin{proof}
The first claim \eqref{eqn:1pt_far} is a straightforward corollary of Theorem \ref{thm:kernel_approx} and the derivative bounds \eqref{eqn:derivative_g_upper2} on the bias function.
\medskip

For \eqref{eqn:1pt_far_int}, using Theorem \ref{thm:kernel_approx} again, we have
\begin{multline*} 
\int_{\cD_{\eta}}|\rho_{N,1}^{g,\star}(z)|\rd\lambda(z)\lesssim \int_{\cD_{\eta}}1+\|g\|_{\mathcal{C}^2(\ball(z,\eta/2))}\rd\lambda(z)
\\
\lesssim 1+\int_{\C}\|f\|_{\mathcal{C}^2(\ball(z,\eta/2))}+\sum_{i=1}^{\fn}|\gamma_i|\int_{\cD_{\eta}}\|\Phi(\zeta_i,\cdot)\|_{\mathcal{C}^2(\ball(z,\eta/2))}\rd\lambda(z)
\lesssim \fC+\sum_{i}|\gamma_i|\log N=\fm.
\end{multline*}
By Lemma \ref{lem:rotated_kernel} and since $\rd\lambda$ is invariant under $PSU(2)$, the bound above translates to any chart, and so we obtain $\int_{\Gamma_{\eta}}|\rho_{N,1}^{g,\star}|\rd\lambda=\OO(\fm)$.
\medskip

For \eqref{eqn:1pt_int}, we only need to evaluate the integral on a large compact set $\cK$ by the same rotation argument. For a sufficiently large constant $C>0$, we define $\varepsilon:=CN^{-1/2} \sqrt{\fm+\log N}$. Note that $g\in\biasc{\varepsilon,\delta,\fC}$, thus we can apply Theorem \ref{thm:kernel_approx} as in the proof of \eqref{eqn:1pt_far_int} above for the integral over the set $\cD_{\varepsilon}$ to get
\begin{align*} 
\int_{\cD_{\varepsilon}}|\rho_{N,1}^{g,\star}(z)|\rd\lambda(z)=\OO(\fm).
\end{align*}
On the other hand, for each singularity $\zeta_i\in\cK$ and $z\in\ball(\zeta_i,\varepsilon)\setminus\ball(\zeta_i,N^{-1/2})$ we have $|\rho_{N,1}^{g,\star}(z)|\lesssim N$, which integrates to $\fm+\log N$ on that region. Because there are $\fn$ many singularities, we collect an error term of $\OO(\fn\fm+\fn\log N)$. Furthermore, if $\gamma_i\leq 0$, then by Theorem \ref{thm:final_bds} we can still bound  $|\rho_{N,1}^{g,\star}|$ by $\OO(N)$ on $\ball(\zeta_i,N^{-1/2})$. Integrating it and adding over the singularities gives an error of order $\fn$. Lastly, for $\gamma_i> 0$, we use the exact bounds from Theorem \ref{thm:final_bds} as follows:
\begin{align*} 
\int_{\ball(\zeta_i,N^{-1/2})}|\rho_{N,1}^{g,\star}(z)|\rd\lambda(z)\lesssim \int_{\ball(\zeta_i,N^{-1/(2-\gamma_i)})}N|z-\zeta_i|^{-\gamma_i}\rd\lambda(z)+\int_{\ball(\zeta_i,N^{-1/2})\setminus\ball(\zeta_i,N^{-1/(2-\gamma_i)})}|z-\zeta_i|^{-2}\rd\lambda(z)
\\
\lesssim \frac{1}{2-\gamma_i}+\log N\frac{1}{2-\gamma_i}=\OO(\frac{\log N}{2-\gamma_i}).
\end{align*}
Summing over all singularities with $\gamma_i>0$, this yields the error term $\sum_{i:\gamma_i>0}\frac{\log N}{2-\gamma_i}$.
\medskip

Next, we move on to \eqref{eqn:2pt_near}. For $z\in\cD_{\eta}$ we have $\sup_{u\in\ball(z,C\theta)}|D^2g(u)|\leq C \fm/\eta^2$ by \eqref{eqn:derivative_g_upper2}. Because $\frac{\fm}{\eta^2}\ll N$, this yields $g(z)-g(w)-2\Re(\partial g(w)(z-w))=\OO(\frac{\fm}{\eta^2}|z-w|^2)$, and so
\begin{align} 
|\hK_{N}^{g,\#}(z,w)|^2&=|\hK_{N}(z,w)|^2\,e^{g(z)-g(w)-2\Re(\partial g(w)(z-w))}
\nonumber
\\
&=|\hK_{N}(z,w)|^2+\OO\big(N^2e^{-cN|z-w|^2}\,|1-e^{g(z)-g(w)-2\Re(\partial g(w)(z-w))}|\big) \nonumber
\\
&=|\hK_{N}(z,w)|^2+\OO(N^2e^{-cN|z-w|^2}|z-w|^2\frac{\fm}{\eta^2})
\label{eqn:hatKg_first}
\end{align}
where we used Lemma \ref{lem:decay} in the second equality and performed a case by case study as follows for the last equality. If $|z-w|^2\frac{\fm}{\eta^2}\leq c$ for a small fixed constant $c>0$, the exponent $|g(z)-g(w)-2\Re(\partial g(w)(z-w))|$ is smaller than $1$. Thus $|1-e^{g(z)-g(w)-2\Re(\partial g(w)(z-w))}|=\OO(|z-w|^2\frac{\fm}{\eta^2})$. On the other hand, if $|z-w|^2\frac{\fm}{\eta^2}> c$, using $\fm/\eta^2\ll N$ we get $e^{-cN|z-w|^2}\,|1-e^{g(z)-g(w)-2\Re(\partial g(w)(z-w))}|=\OO(e^{-cN|z-w|^2})$ and $|z-w|^2\frac{\fm}{\eta^2}> c$ in this case, so \eqref{eqn:hatKg_first} holds. Moreover, using $N|z-w|^2e^{-cN|z-w|^2}=\OO(1)$ we can simplify \eqref{eqn:hatKg_first} and obtain
\begin{align} 
|\hK_{N}^{g,\#}(z,w)|^2=|\hK_{N}(z,w)|^2+\OO(Ne^{-cN|z-w|^2}\frac{\fm}{\eta^2})
\label{eqn:hatKg_first2}
\end{align}
which also gives $|\hK_{N}^{g,\#}(z,w)|=\OO(Ne^{-cN|z-w|^2})$ as $\fm/\eta^2\ll N$.
On the other hand, by Theorem \ref{thm:kernel_approx}, 
\begin{align}
|\hK_{N}^{g}(z,w)|^2-|\hK_{N}^{g,\#}(z,w)|^2&=|\hK_{N}^{g,\#}(z,w)+\OO(\frac{\fm}{\eta^2})|^2-|\hK_{N}^{g,\#}(z,w)|^2 \nonumber 
\\
&=\OO\Big(Ne^{-cN|z-w|^2}\frac{\fm}{\eta^2}+\frac{\fm^2}{\eta^4}\Big). \label{eqn:hatKg_second} 
\end{align}
Finally, combining \eqref{eqn:hatKg_first2} with \eqref{eqn:hatKg_second} and noting that $|\hK_{N}(z,w)|^2=\frac{N^2}{(1+|\varphi_w(z)|^2)^{N-1}}$ finishes the proof of \eqref{eqn:2pt_near}.

\medskip

Lastly, for \eqref{eqn:2pt_far}, by the reproducing property $\int_{\C}\rho_{N,2}^{g,\star}(z,w)\rd\lambda(w)=\hK_N^{g}(z,z)=N+\rho_{N,1}^{g,\star}(z)$ and $\int_{\C}\frac{N^2}{(1+|\varphi_z(w)|^2)^{N-1}}\rd\lambda(w)=N$. Hence
\begin{align*}
\int_{\C\setminus\ball(z,C\theta)}\rho_{N,2}^{g,\star}(z,w)\, \rd\lambda(w)=\rho_{N,1}^{g,\star}(z)-\int_{\ball(z,C\theta)}\Big(\rho_{N,2}^{g,\star}(z,w)-\frac{N^2}{(1+|\varphi_z(w)|^2)^{N-1}}\Big)\rd\lambda(w)
\\
+\int_{\C\setminus\ball(z,C\theta)}\frac{N^2}{(1+|\varphi_z(w)|^2)^{N-1}}\rd\lambda(w).
\end{align*}
The first term is $\OO(\frac{\fm}{\eta^2})$ by \eqref{eqn:1pt_far}, and the second is $\OO(\frac{\fm}{\eta^2}+\frac{\fm^2\theta^2}{\eta^4})=\OO(\frac{\fm}{\eta^2})$ by \eqref{eqn:2pt_near} and $\fm\log N\leq N\eta^2$. For the last integral, by the change of variables $\xi=\varphi_z(w)$, it is at most $N(1+C^2\theta^2)^{-N}=\OO(N^{-D})$. 
\end{proof}

Before stating the localization proposition we record the following observation which simplifies the presentation. For $\omega\in\SS$ and bias function $g$ on $\SS$, we denote $G:=g\circ\fu_{\omega}$. Because $\sigma$ is the push-forward of $\lambda$ by $\fu_\omega$,
\begin{gather} \label{eqn:1pt}
\Ex_N^g[L_N(h)]=\int_{\C}h(\fu_\omega(z))\rho_{N,1}^{G,\star}(z)\,\rd\lambda(z),
\\
\Ex_N^g\Big[\sum_{i\neq j}H(u_i,u_j)\Big]=\int_{\C^2}H(\fu_\omega(z),\fu_\omega(w))\,\rho_{N,2}^{G}(z,w)\,\rd\lambda(z)\,\rd\lambda(w), \label{eqn:2pt}
\end{gather}
for suitable functions $h:\SS\to\R$ and $H:\SS\times\SS\to\R$.

In the proposition below, we assume for convenience that the constant $\fn$, representing the number of singularities, is set to be at least $1$. The case with no singularities can also be accommodated by taking $\fn=1$ and $\gamma_1=0$, in which case all the inequalities in the proposition remain valid. Similarly, we set $\fC=1$ even when $h$ is the zero function.

\begin{proposition}\label{prop:localization}
Let $\fn\in\mathbb{Z}^{+}$, $\delta\gg \eta\gg\theta$, $\fC\geq 1$, $v_1,\dots,v_{\fn}\in\SS$ pairwise separated by at least $\delta$ distance, $\gamma_1,\dots,\gamma_{\fn}\in(-\infty,2)$ and $h\in\cF_{\eta,\fC}(\SS)$. If the parameters satisfy 
\begin{align*} 
((\fn+\fs)\,\fm\log N)^{5}\ll N\eta^2,\quad {\rm where}\ \ \fm,\fs\ {\rm are\ as\ in}\ \eqref{eqn:fm}
\end{align*}
then we have
\begin{align*} 
\log\Ex_{N}\Big[e^{L_N\big(h+\sum_{i=1}^{\fn}\gamma_i G_{\SS}(\cdot,v_i)\big)}\Big]=&\log\Ex_{N}\Big[e^{L_N\big(\chi\cdot(h+\sum_{i=1}^{\fn}\gamma_i G_{\SS}(\cdot,v_i))\big)}\Big]
\\
&+\frac{1}{2}\Big\langle(1-\chi) \cdot\big(h+\sum_{i=1}^{\fn}\gamma_iG_{\SS}(\cdot,v_i)\big),\ (1+\chi)\cdot\big(h+\sum_{i=1}^{\fn}\gamma_iG_{\SS}(\cdot,v_i)\big)\Big\rangle
\\
&+\OO\Big(\frac{((\fn+\fs)\,\fm\log N)^{5}}{N\eta^2}\Big)
\end{align*}
where $\chi=\sum_{i=1}^{\fn}\chi_{i}$ with $\chi_{i}$ the bump function around $v_i$ on scale $\eta$.
\end{proposition}

\begin{proof} We define the transition function from the full expression to the localized one
\begin{align*} 
F(t)=\log\Ex_{N}\big[e^{L_N(g+tf)}\big]
\end{align*}
where
\begin{align}\label{eqn:local_nonlocal}
f=(1-\chi) \cdot\big(h+\sum_{i=1}^{\fn}\gamma_iG_{\SS}(\cdot,v_i)\big),\quad g=\chi \cdot\big(h+\sum_{i=1}^{\fn}\gamma_iG_{\SS}(\cdot,v_i)\big).
\end{align}
Its derivative is
\begin{align} \label{eqn:loop_applied}
F'(t)=\Ex_{N}^{g+tf}[L_N(f)]=\inner{f}{g+tf}+\frac{\Ex_{N}^{g+tf}\big[L_N(\Delta_{\SS }f)+L_N(\nabla_{\SS}f\cdot\nabla_{\SS}(g+tf))-2A\big]}{N}
\end{align}
where $A$ is given in \eqref{Ani}. The evaluation of the error terms is as follows. 

Note that $(1-\chi)\in\cF_{\eta,C\fn\log N}(\SS\setminus\bigcup_{i}\balls(v_i,\eta))$. Let $\Psi_{v}$ denote an $\eta$-scale regularization of $G_{\SS}(\cdot,v)$ so that they are equal outside $\balls(v,\eta)$. Then, because $h\in\cF_{\eta,\fC}(\SS)$ and $\Psi_{v_i}\in \cF_{\eta,C\log N}(\SS)$, Lemma \ref{lem:func_class} shows that 
\begin{align*} 
h+\sum_{i=1}^{\fn}\gamma_i\Psi_{v_{i}}\in\cF_{\eta,C\fm}(\SS),\quad {\rm and\ so}\quad f\in\cF_{\eta,C\fn\fm\log N}(\SS\setminus\bigcup_{i}\balls(v_i,\eta))
\end{align*}
where $f$ is defined in \eqref{eqn:local_nonlocal}. So we can decompose it as $f=\sum_{j=1}^{M}\alpha_jf_j$ where $f_j\in \cS_{\eta_j}(\SS\setminus\cup_{i}\balls(v_i,\eta))$ with $\eta_j\in[\eta,1]$ supported in $\balls(\omega_j,\eta_j)\setminus(\bigcup_{i}\balls(v_i,\eta))$ for every $j=1,\dots,M$ and $\sum|\alpha_j|\leq C\fn\fm\log N$. For each of these functions we define $\phi_{j}=f_{j}\circ\fu_{\omega_{j}}$ and the bias in the chart centered at $\omega_j$, i.e. $G_j=(g+tf)\circ\fu_{\omega_{j}}$. Using \eqref{eqn:1pt}, and $\Delta_{\SS}f_j(\fu_{\omega_j}(z))=\frac{\Delta\phi_j(z)}{\lambda(z)}$
\begin{align*} 
\Ex_{N}^{g+tf}\big[L_N(\Delta_{\SS }f)]=\sum_{j=1}^{M}\alpha_j\int_{\C}\Delta\phi_j(z) \,\rho_{N,1}^{G_j,\star}(z)\,\frac{\rd^2z}{\pi}=\OO\Big(\fn\fm\log N\cdot\sup_{j\in[\![M]\!],z\in\supp(\phi_j)}|\rho_{N,1}^{G_j,\star}(z)|\Big)
\end{align*}
where we used that $|\Delta\phi_j|\leq\frac{1}{\eta_j^2}$ and area of $\supp(\phi_j)$ is $\OO(\eta_j^2)$. 

Similarly, using $\nabla_{\SS}f_j\cdot\nabla_{\SS}(g+tf)(\fu_{\omega_j}(z))=\frac{\Re(\partialbar\phi_j(z)\partial G_j(z))}{\lambda(z)}$, Cauchy-Schwarz inequality, and $\|\partial G_j\|_{L^2(\supp(\phi_j))}\lesssim\|\nabla_{\SS}(g+tf)\|_{L^2(\SS\setminus\cup_{i}\balls(v_i,\eta))}\lesssim\fm$ by triangle inequality,
\begin{multline*}
\Ex_{N}^{g+tf}\big[L_N(\nabla_{\SS}f\cdot\nabla_{\SS}(g+tf))\big]=\sum_{j=1}^{M}\alpha_j\int_{\supp(\phi_j)}\frac{\Re\big(\partialbar\phi_j(z)\,\partial G_j(z)\big)}{\lambda(z)}\,\rho_{N,1}^{G_j,\star}(z)\rd\lambda(z)
\\
=\OO\Big(\sup_{j\in[\![M]\!],z\in\supp(\phi_j)}|\rho_{N,1}^{G_j,\star}(z)|\cdot \sum|\alpha_j|\cdot \|\partial G_j\|_{L^2(\supp(\phi_j))}\cdot\|\partial\phi_j\|_{L^2}\Big)
\\
=\OO\Big(\sup_{j\in[\![M]\!],z\in\supp(\phi_j)}|\rho_{N,1}^{G_j,\star}(z)|\cdot (\fn\fm\log N)\cdot \fm\Big)=\OO\Big(\sup_{j\in[\![M]\!],z\in\supp(\phi_j)}|\rho_{N,1}^{G_j,\star}(z)|\cdot \fn\fm^2\log N\Big).
\end{multline*}

Note that the bias on the sphere can be written as
\begin{align*} 
g+tf=\big(1-(1-t)(1-\chi)\big)h-(1-t)(1-\chi)\sum_{i=1}^{\fn}\gamma_i\Psi_{v_i}+\sum_{i=1}^{\fn}\gamma_iG_{\SS}(\cdot,v_i).
\end{align*}
Combining this with $(1-\chi)\in\cF_{\eta,C\fn}(\SS)$ we obtain by Lemma \ref{lem:func_class} that $g+tf\in\biass{\eta,\delta,C\fn\fm}$, thus
\begin{align} \label{eqn:G_ibias}
G_j\in\biasc{\eta,\delta,C\fn\fm},
\end{align}
so that the $\fm$ constant for $G_j$ in Lemma \ref{lem:used_kernel_props} becomes $C\fn\fm$.
 
 As the support of $f_j$ is at least $\eta$ away from the singularities of the bias $g+tf$, we have by \eqref{eqn:1pt_far} and \eqref{eqn:G_ibias}, (since $(\fn\fm\log N)^2\leq N\eta^2$ we can apply it),
\begin{align*} 
\sup_{j\in[\![M]\!],z\in\supp(\phi_j)}|\rho_{N,1}^{G_j,\star}(z)|=\OO\Big(\frac{\fn\fm}{\eta^2}\Big)
\end{align*}
Substituting this, we collect an error term of size $\OO(\frac{\fn^2\fm^3\log N}{\eta^2})$ from the first two terms in the loop equation.\\

For the third error term, since $G_{\SS}(\fu_\omega(z),\fu_\omega(w))=\Phi(z,w)-\frac{1}{2}$,
\begin{align*}
\nabla_{\SS}f_j(\fu_{\omega_j}(z))\cdot\nabla_{\SS,u}G_{\SS}(\fu_{\omega_j}(z),\fu_{\omega_j}(w))=\frac{\Re\big(\partialbar\phi_j(z)\,\partial_z\Phi(z,w)\big)}{\lambda(z)}
\end{align*}
where
\begin{align*}
\partial_z\Phi(z,w)=-\frac{1}{2(z-w)}+\frac{\bar z}{2(1+|z|^2)}=\frac{1+\bar zw}{2(1+|z|^2)(w-z)}=\frac{1}{2(1+|z|^2)\varphi_z(w)}.
\end{align*}
Applying \eqref{eqn:2pt} with $H(u,v)=\nabla_{\SS}f_j(u)\cdot\nabla_{\SS,u}G_{\SS}(u,v)$ and \eqref{eqn:1pt} with $h(v)=\int_{\SS}\nabla_{\SS}f_j(u)\cdot\nabla_{\SS,u}G_{\SS}(u,v)\rd\sigma(u)$ (which has mean zero by \eqref{Green} and Fubini, so $\sum_k h(u_k)=L_N(h)$), we obtain
\begin{align*}
\Ex_N^{g+tf}[A]=\sum_{j}\alpha_j\int_{\C^2}\frac{\Re\big(\partialbar\phi_j(z)\,\partial_z\Phi(z,w)\big)}{\lambda(z)}\Big(\rho_{N,2}^{G_j}(z,w)-N\rho_{N,1}^{G_j,\star}(w)\Big)\rd\lambda(z)\rd\lambda(w).
\end{align*}
Note that
\begin{align*}
\rho_{N,2}^{G_j}(z,w)-N\rho_{N,1}^{G_j,\star}(w)&=\rho_{N,1}^{G_j}(z)\rho_{N,1}^{G_j}(w)-N\rho_{N,1}^{G_j,\star}(w)-\rho_{N,2}^{G_j,\star}(z,w)
\\
&=\rho_{N,1}^{G_j,\star}(z)\rho_{N,1}^{G_j,\star}(w)+N\rho_{N,1}^{G_j,\star}(z)+N^2-\rho_{N,2}^{G_j,\star}(z,w).
\end{align*}
The second and third terms do not depend on $w$, so their contribution is zero as $\int_{\C}\frac{1}{\varphi_z(w)}\rd\lambda(w)=0$. Here we used the fact that $\varphi_z\in PSU(2)$ and the measure $\rd\lambda$ is $PSU(2)$ invariant, so by change of variables $\xi=\varphi_z(w)$,
\begin{align} \label{eqn:rotation_int}
\int_\C\frac{1}{\varphi_z(w)}\psi(|\varphi_{z}(w)|)\rd\lambda(w)=\int_\C\frac{1}{\xi}\psi(|\xi|)\rd\lambda(\xi)=0
\end{align}
where $\psi:[0,\infty)\to\R$ is any bounded function.

Thus $\Ex_N^{g+tf}[A]=\sum_j\alpha_j(A_j-B_j)$ where
\begin{align*}
A_j=&\int_{\C^2}\frac{\Re\big(\partialbar\phi_j(z)\,\partial_z\Phi(z,w)\big)}{\lambda(z)}\,\rho_{N,1}^{G_j,\star}(z)\rho_{N,1}^{G_j,\star}(w)\rd\lambda(z)\rd\lambda(w),
\\
B_j=&\int_{\C^2}\frac{\Re\big(\partialbar\phi_j(z)\,\partial_z\Phi(z,w)\big)}{\lambda(z)}\,\rho_{N,2}^{G_j,\star}(z,w)\rd\lambda(z)\rd\lambda(w).
\end{align*}
We bound $A_j$ and $B_j$ separately.

\bigskip

\textit{Bound on $A_j$.} The integrand is non-zero only when $z$ is in $\supp(\phi_j)$ which is $\eta$ far from all singularities. So, we split the integral into two regions for $w$: $\ball(z,c\eta)$ and $\ball(z,c\eta)^{\rm c}$ for some small fixed constant $c>0$,
\begin{align*}
|A_j|\lesssim &\,\frac{1}{\eta_j}\sup_{w\in \cD_{c\eta}}|\rho_{N,1}^{G_j,\star}(w)|\int_{\supp(\phi_j)}|\rho_{N,1}^{G_j,\star}(z)|\Big(\int_{\ball(z,c\eta)}\frac{1}{|z-w|}\rd\lambda(w)\Big)\rd\lambda(z)+\frac{1}{\eta_j\eta}\Big(\int_{\C}|\rho_{N,1}^{G_j,\star}(z)|\rd\lambda(z)\Big)^2
\\
\lesssim &\,\sup_{w\in \cD_{c\eta}}|\rho_{N,1}^{G_j,\star}(w)|\cdot\int_{\cD_{c\eta}}|\rho_{N,1}^{G_j,\star}(z)|\rd\lambda(z)+\frac{1}{\eta^2}\Big(\int_{\C}|\rho_{N,1}^{G_j,\star}(z)|\rd\lambda(z)\Big)^2
\end{align*}
where we used $\|\partialbar\phi_j\|_{\infty}\leq\frac{1}{\eta_j}$, $\partial_z\Phi(z,w)\lesssim\frac{1}{\eta}$ when $|z-w|\geq c\eta$, and $\eta\leq \eta_j$. Substituting \eqref{eqn:1pt_far}, \eqref{eqn:1pt_far_int}, and \eqref{eqn:1pt_int} (and using \eqref{eqn:G_ibias}) we obtain
\begin{align*}
|A_j|&\lesssim \frac{\fn\fm}{\eta^2}\cdot\fn\fm+\frac{1}{\eta^2}\big(\fn\cdot\fn\fm+\fn\log N+\sum_{i:\gamma_i>0}\frac{\log N}{2-\gamma_i}\big)^2\lesssim \frac{1}{\eta^2}\Big(\fn^4\fm^2+\fn^2(\log N)^2+(\log N)^2\big(\sum_{i:\gamma_i>0}\frac{1}{2-\gamma_i}\big)^2\Big).
\end{align*}

\bigskip

\textit{Bound on $B_j$.} The unbiased part of $\rho_{N,2}^{G_j,\star}$ does not contribute: by \eqref{eqn:rotation_int} with $\psi(x)=(1+x^2)^{-(N-1)}$,
\begin{align*}
\int_{\C}\partial_z\Phi(z,w)\frac{N^2}{(1+|\varphi_z(w)|^2)^{N-1}}\rd\lambda(w)=\frac{1}{2(1+|z|^2)}\int_{\C}\frac{1}{\varphi_z(w)}\psi(|\varphi_z(w)|)\rd\lambda(w)=0.
\end{align*}
So, denoting $E(z,w):=\rho_{N,2}^{G_j,\star}(z,w)-\frac{N^2}{(1+|\varphi_z(w)|^2)^{N-1}}$, which is symmetric in $z,w$, we can symmetrize the integrand:
\begin{align}\label{eqn:B_i_symmetrized}
B_j=\frac12\int_{\C^2}\Big(\frac{\Re\big(\partialbar\phi_j(z)\,\partial_z\Phi(z,w)\big)}{\lambda(z)}+\frac{\Re\big(\partialbar\phi_j(w)\,\partial_w\Phi(z,w)\big)}{\lambda(w)}\Big)E(z,w)\rd\lambda(z)\rd\lambda(w).
\end{align}
The reason we symmetrize the integrand is as follows: although individually the terms contain a singularity as $z\to w$, in the sum, it cancels out and we obtain a smooth function. This is easier to see on the sphere. Note that
\begin{align*} 
\nabla_{\SS}f(u)\cdot\nabla_{\SS,u}G_{\SS}(u,v)=\frac{\nabla_{\SS}f(u)\cdot v}{|u-v|^2}-\frac{\nabla_{\SS}f(u)\cdot u (u\cdot v)}{|u-v|^2}=\frac{\nabla_{\SS}f(u)\cdot v}{|u-v|^2}=\frac{\nabla_{\SS}f(u)\cdot (v-u)}{|u-v|^2}
\end{align*}
where we used $\nabla_{\SS}f(u)\in T_u\SS$, so perpendicular to $u$. This yields, denoting $u=\fu_{\omega}(z)$ and $v=\fu_{\omega}(w)$:
\begin{align*} 
\frac{\Re\big(\partialbar\phi_j(z)\,\partial_z\Phi(z,w)\big)}{\lambda(z)}+\frac{\Re\big(\partialbar\phi_j(w)\,\partial_w\Phi(z,w)\big)}{\lambda(w)}=\frac{\big(\nabla_{\SS}f_{j}(u)-\nabla_{\SS}f_{j}(v)\big)\cdot (v-u)}{|u-v|^2}=\OO(\frac{1}{\eta_j^2}).
\end{align*}
By this, the bracket in \eqref{eqn:B_i_symmetrized} is $\OO(\eta_j^{-2})$ and it vanishes unless $z$ or $w$ is in $\supp(\phi_j)$. Thus, by symmetry,
\begin{multline*}
|B_j|\lesssim\frac{1}{\eta_j^2}\int_{\supp(\phi_j)}\Big(\int_{|\varphi_z(w)|<C\theta}|E(z,w)|\rd\lambda(w)+\int_{|\varphi_z(w)|>C\theta}\Big(\rho_{N,2}^{G_j,\star}(z,w)+\frac{N^2}{(1+|\varphi_z(w)|^2)^{N-1}}\Big)\rd\lambda(w)\Big)\rd\lambda(z)
\\
=\OO\Big(\frac{\fn\fm}{\eta^2}\Big)
\end{multline*}
where we used \eqref{eqn:2pt_near} and \eqref{eqn:2pt_far} with \eqref{eqn:G_ibias}, and that the volume of $\supp(\phi_j)$ is $\OO(\eta_j^2)$. For the integral involving the term $\frac{N^2}{(1+|\varphi_z(w)|^2)^{N-1}}$ we used the change of variables $\xi=\varphi_z(w)$ and the $PSU(2)$-invariance of $\rd\lambda$:
\begin{align*}
\int_{|\varphi_z(w)|>C\theta}\frac{N^2}{(1+|\varphi_z(w)|^2)^{N-1}}\rd\lambda(w)=\int_{|\xi|>C\theta}\frac{N^2}{(1+|\xi|^2)^{N+1}}\frac{\rd^2\xi}{\pi}=N(1+C^2\theta^2)^{-N}=\OO(N^{-D}).
\end{align*}

Hence, using $\sum_{j=1}^{M}|\alpha_j|\leq C\fn\fm\log N$ we obtain
\begin{align*} 
|\Ex_N^{g+tf}[A]|=\OO\Big(\frac{1}{\eta^2}\Big(\fn^5\fm^3(\log N)+\fn^3\fm(\log N)^3+\fn\fm(\log N)^3\big(\sum_{i:\gamma_i>0}\frac{1}{2-\gamma_i}\big)^2\Big)\Big)
\end{align*}

Substituting all bounds we obtained into \eqref{eqn:loop_applied} and integrating it over $t$ from $0$ to $1$, we obtain
\begin{align} 
\log\Ex_{N}\big[e^{L_N(g+f)}\big]=&\, \log\Ex_{N}\big[e^{L_N(g)}\big]+\inner{f}{g+\frac{f}{2}}
\nonumber
\\
&+\OO\Big(\frac{1}{N\eta^2}\Big(\fn^5\fm^3(\log N)+\fn^3\fm(\log N)^3+\fn\fm(\log N)^3\big(\sum_{i:\gamma_i>0}\frac{1}{2-\gamma_i}\big)^2\Big)\Big)
\label{eqn:localization_ugly}
\end{align}
Noting 
\begin{align*} 
\inner{f}{g+\frac{f}{2}}=\frac{1}{2}\Big\langle(1-\chi) \cdot\big(h+\sum_{i=1}^{\fn}\gamma_iG_{\SS}(\cdot,v_i)\big),\ (1+\chi)\cdot\big(h+\sum_{i=1}^{\fn}\gamma_iG_{\SS}(\cdot,v_i)\big)\Big\rangle
\end{align*}
finishes the proof.
\end{proof}

\bigskip

\section{Decoupling}\label{sec:decoupling}

In this section, we show that the isolated local functions in the Laplace transform decorrelate. This follows from a kernel comparison argument and uses the off-diagonal decay of Theorem \ref{thm:kernel_decay}. The main novelty of this decoupling argument is that it also covers the range $\gamma_i>0$. \\

Below we denote the bump function on $\SS$ around the point $v_i\in\SS$ of scale $\eta$ by $\chi_{i}$. Also, recall that $\Psi_{v}$ denotes an $\eta$ scale regularization of $G_{\SS}(\cdot,v)$ so that they are equal outside $\balls(v,\eta)$. And we denote the local singularity by $\Upsilon_v=G_{\SS}(\cdot,v)-\Psi_v$, which is $\log$ minus the regularized $\log$ on scale $\eta$ on the sphere.

\begin{proposition}\label{prop:decoupling} Uniformly in $\gamma_1,\dots,\gamma_{\fn}\in[-\frac{N\delta^2}{(\log N)^2},2-\frac{(\log N)^2}{N\delta^2}]$, $v_1,\dots,v_{\fn}\in\SS$ satisfying $|v_i-v_j|_{\R^3}>\delta$, and $f\in\cF_{\eta,\fC}(\SS)$ satisfying $\fm\ll N^{1/2}\eta$ with $\fm$ as in \eqref{eqn:fm}, where $\theta\ll\eta\ll\delta$, we have
\begin{align*}
\Ex_{N}\left[e^{\sum_{i=1}^{\fn} L_N(\gamma_i\Upsilon_{v_i}+f\chi_{i})}\right]=\prod_{i=1}^{\fn}\Ex_{N}\left[e^{L_N(\gamma_i\Upsilon_{v_i}+f\chi_{i})}\right]\big(1+\OO(N^{-D})\big),
\end{align*}
where $\chi_{i}$ is the bump function around $v_i$ on scale $\eta$.
\end{proposition}

\begin{proof}
Note that it suffices to prove
\begin{align} \label{eqn:iteration}
\Ex_{N}\left[e^{\sum_{i=1}^{\fn}L_N(\gamma_i\Upsilon_{v_i}+f\chi_{i})}\right]=\Ex_{N}\left[e^{L_N(\gamma_1\Upsilon_{v_1}+f\chi_{1})}\right]\Ex_{N}\left[e^{\sum_{i=2}^{\fn}L_N(\gamma_i\Upsilon_{v_i}+f\chi_{i})}\right]\big(1+\OO(N^{-D})\big)
\end{align}
as the proof can be applied iteratively. Note that, by the rotational symmetry of the ensemble, without loss of generality, we can assume that $v_1$ is the south pole. Let $\zeta_i=\fu^{-1}(v_i)$, so that $\zeta_1=0$,
\begin{align*}
h=\big(\gamma_1\Upsilon_{v_1}+f\chi_{1}\big)\circ\fu,\quad r=\sum_{i=2}^{\fn}\big(\gamma_i\Upsilon_{v_i}+f\chi_{i}\big)\circ\fu
\end{align*}
and define
\begin{align*}
H(t)=\log\Ex_{N}[e^{L_N(th)}], \quad R(t)=\log\Ex_{N}[e^{L_N(r+th)}].
\end{align*}
With these, we can write
\begin{multline*}
\log\Ex_{N}[e^{L_N(r+h)}]-\log\Ex_{N}[e^{L_N(r)}]-\log\Ex_{N}[e^{L_N(h)}]=\big(R(1)-R(0)\big)-\big(H(1)-H(0)\big)=\int_{0}^{1}R'(t)-H'(t)\,\rd t
\\
=\int_{0}^{1}\Ex_{N}^{r+th}[L_N(h)]-\Ex_{N}^{th}[L_N(h)]\,\rd t=\int_{0}^{1}\int_{\C}h(z)\Big(\hK_{N}^{r+th}(z,z)-\hK_{N}^{th}(z,z)\Big)\rd\lambda(z)\,\rd t.
\end{multline*}
Using Theorem \ref{thm:final_bds}, we can bound the integral on $z\in\ball(\zeta_1,\rho)$ with $\rho=e^{-N\delta^2/C}$ for a large constant $C>0$, as follows. If $\gamma_1\leq 0$, there exists a constant $C>0$ such that:
\begin{multline*}
\int_{\ball(\zeta_1,\rho)}|h(z)|\Big|\hK_{N}^{r+th}(z,z)-\hK_{N}^{th}(z,z)\Big|\rd\lambda(z)\lesssim (CN)^{1-\gamma_1/2}\int_{0}^{\rho}|\log x|\, x^{1-\gamma_1}\rd x
\\
\lesssim (CN\rho^2)^{1-\gamma_1/2}|\log \rho|
\lesssim N\rho^2\,|\log \rho| \ll N^{-D}
\end{multline*}
where we used the fact that $\delta\gg N^{-1/2}(\log N)^{1/2}$. On the other hand, if $\gamma_1> 0$, there exists a $C>0$ such that:
\begin{align*}
\int_{\ball(\zeta_1,\rho)}|h(z)|\Big|\hK_{N}^{r+th}(z,z)-\hK_{N}^{th}(z,z)\Big|\rd\lambda(z)\lesssim N\int_{0}^{\rho}|\log x|\, x^{1-\gamma_1}\rd x
\lesssim \frac{N\rho^{2-\gamma_1}|\log \rho|}{(2-\gamma_1)^2}
\ll N^{-D}
\end{align*}
where we used $2-\gamma_1>\frac{(\log N)^2}{N\delta^2}$.

Furthermore, for the region $|z-\zeta_1|>\rho$, we use Lemma \ref{lem:kernel_comp} below with $z=w$, as $\supp h\subseteq\ball(\zeta_1,C\eta)$:
\begin{align*}
\int_{\ball(\zeta_1,\rho)^{\rm c}}|h(z)|\Big|\hK_{N}^{r+th}(z,z)-\hK_{N}^{th}(z,z)\Big|\rd\lambda(z)\lesssim e^{-cN\delta^2}.
\end{align*}
These two bounds prove \eqref{eqn:iteration}.
\end{proof}

\begin{lemma} \label{lem:kernel_comp} Let $r$ and $h$ be defined as in the proof of Proposition \ref{prop:decoupling}, and $\zeta_1$ is set to be $0$. Then, uniformly in $z,w\in\ball(\zeta_1,C\eta)\setminus\ball(\zeta_1,\rho)$ with $\rho=e^{-N\delta^2/C}$ and $t\in[0,1]$ we have
\begin{align*}
\Big|\hK_{N}^{r+th}(z,w)-\hK_{N}^{th}(z,w)\Big|=\OO(e^{-cN\delta^2}).
\end{align*}
\end{lemma}

\begin{proof}
For simplicity in notation, we will omit the $t$ parameter as it leads to no change. Fix $z,w\in\ball(\zeta_1,C\eta)\setminus\ball(\zeta_1,\rho)$ arbitrarily. Using the reproducing property of the kernel we get
\begin{align}
K_{N}^{r+h}(z,w)&=\int_{\C}K_{N}^{h}(z,\xi)K_{N}^{r+h}(\xi,w)\mu_{N}^{h}(\xi)\frac{\rd^2\xi}{\pi}
\nonumber
\\
&=\int_{\C}K_{N}^{h}(z,\xi)K_{N}^{r+h}(\xi,w)\mu_{N}^{r+h}(\xi)\frac{\rd^2\xi}{\pi}-\int_{\C}K_{N}^{h}(z,\xi)K_{N}^{r+h}(\xi,w)\big(\mu_{N}^{r+h}(\xi)-\mu_{N}^{h}(\xi)\big)\frac{\rd^2\xi}{\pi}
\nonumber
\\
&=K_{N}^{h}(z,w)-\sqrt{\frac{\lambda(z)\lambda(w)}{\mu_{N}^{h}(z)\mu_{N}^{h}(w)}}\int_{\supp(r)}\hK_{N}^{h}(z,\xi)\hK_{N}^{r+h}(\xi,w)\big(e^{r(\xi)/2}-e^{-r(\xi)/2}\big)\rd\lambda(\xi)
\label{eqn:Kr+h_h}
\end{align}
where we used $\mu_{N}^{r+h}(w)=\mu_{N}^{h}(w)$ and $\mu_{N}^{r+h}(\xi)=\mu_{N}^{h}(\xi)$ outside the support of $r$. We define
\begin{align*}
r_i=\big(\gamma_i\Upsilon_{v_i}+f\chi_{i}\big)\circ\fu, \quad {\rm for}\ i=2,\dots,\fn
\end{align*}
so that $r=\sum_{i=2}^{\fn}r_i$. As $\mu_{N}^{r+h}(z)=\mu_{N}^{h}(z)$ as well, multiplying both sides of \eqref{eqn:Kr+h_h} by $\sqrt{\mu_{N}^{h}(z)\mu_{N}^{h}(w)/(\lambda(z)\lambda(w))}$ we obtain
\begin{align*}
\hK_{N}^{r+h}(z,w)=\hK_{N}^{h}(z,w)-\sum_{i=2}^{\fn}\int_{\supp(r_i)}\hK_{N}^{h}(z,\xi)\hK_{N}^{r+h}(\xi,w)\big(e^{r_i(\xi)/2}-e^{-r_i(\xi)/2}\big)\rd\lambda(\xi).
\end{align*}

Fix an arbitrary $i=2,\dots,\fn$ and consider the integral over $\supp(r_i)$. By the rotational invariance of the biased kernel as in Lemma \ref{lem:rotated_kernel}, without loss of generality we can assume that $\zeta_1$ and $\zeta_i$ are in a fixed compact set $\cK$ in $\C$. By Theorem \ref{thm:kernel_decay} (with $\xi$ in place of $w$), $|\hK_{N}^{h}(z,\xi)|=\OO(e^{-cN\delta^2})$ in the integration domain, since $|\xi-z|\geq c\delta$ there and $h\equiv0$ on $\ball(\xi,c\delta)$. In addition, note that 
\begin{align*} 
|e^{r_i(\xi)/2}-e^{-r_i(\xi)/2}|\leq e^{|r_i(\xi)|/2} \lesssim \Big(\frac{C}{|\xi-\zeta_i|^{1/2}}\Big)^{|\gamma_i|}\, e^{\fC}
\end{align*}

 If $\gamma_i>0$, by Theorem \ref{thm:final_bds} and Cauchy-Schwarz inequality
\begin{align*}
|\hK_{N}^{r+h}(\xi,w)|\leq \hK_{N}^{r+h}(w,w)^{1/2}\,\hK_{N}^{r+h}(\xi,\xi)^{1/2}\leq \frac{(NC)^{\frac{1}{2}+\max(-\gamma_1/4,0)}}{\rho}\frac{N^{1/2}}{|\xi-\zeta_i|^{\gamma_i/2}}
 \end{align*}
Since $|\gamma_1|\ll\frac{N\delta^2}{\log N}$ and $\fC\ll N\delta^2$ we obtain
\begin{align*}
\int_{\supp(r_i)}\Big|\hK_{N}^{h}(z,\xi)\hK_{N}^{r+h}(\xi,w)(e^{r_i(\xi)/2}-e^{-r_i(\xi)/2})\Big|\,\rd\lambda(\xi)\lesssim e^{-cN\delta^2}\int_{\ball(\zeta_i,C\eta)}\frac{1}{|\xi-\zeta_i|^{\gamma_i}}\rd\lambda(\xi)\lesssim e^{-cN\delta^2}.
\end{align*}
where we also used $\gamma_i< 2-\frac{(\log N)^2}{N\delta^2}$ in the last inequality. On the other hand, if $\gamma_i\leq0$, by Theorem \ref{thm:final_bds} and Cauchy-Schwarz inequality again
\begin{align*} 
|\hK_{N}^{r+h}(\xi,w)|\leq \frac{(NC)^{\frac{1}{2}+\max(-\gamma_1/4,0)}}{\rho}(NC)^{1/2-\gamma_i/4}|\xi-\zeta_i|^{-\gamma_i/2}
\end{align*}
 Thus, similarly we obtain
\begin{multline*}
\int_{\ball(\zeta_i,C\eta)}\Big|\hK_{N}^{h}(z,\xi)\hK_{N}^{r+h}(\xi,w)(e^{r_i(\xi)/2}-e^{-r_i(\xi)/2})\Big|\,\rd\lambda(\xi)
\\
\lesssim e^{-cN\delta^2} \int_{\ball(\zeta_i,C\eta)}\frac{1}{|\xi-\zeta_i|^{\gamma_i/2}}\frac{1}{|\xi-\zeta_i|^{-\gamma_i/2}} \rd\lambda(\xi)\lesssim e^{-cN\delta^2}
\end{multline*}
where we used $|\gamma_1|,|\gamma_i|\ll \frac{N\delta^2}{\log N}$ in the first inequality. We also assumed that the constant $C$ in $\rho$ is taken to be sufficiently large so that $e^{-cN\delta^2}$ dominates the $1/\rho=e^{N\delta^2/C}$ factor that appears in the upper bound of $|\hK_{N}^{r+h}(\xi,w)|$.

Therefore, $\hK_{N}^{r+h}(z,w)=\hK_{N}^{h}(z,w)+\OO(e^{-cN\delta^2})$ which finishes the proof.
\end{proof}

\bigskip

\section{Proof of main theorems}\label{sec:proofs}

\begin{proposition}\label{prop:freezing} Let $\fC\geq 1$, $\theta\ll\eta\ll\iota\leq1$, $v\in\SS$, $\gamma<2$, and let $\chi$ be the bump function around $v$ on scale $\eta$. Let $f:\SS\to \R$ be such that $\chi f\in\cF_{\eta,\fC}(\SS)$ and $|\nabla_{\SS}f|\leq\fC/\iota$ on $\balls(v,2\eta)$. If $\fm:=\fC+|\gamma|\log N\ll N^{1/2}\eta$, then
\begin{align*} 
\Ex_{N}\left[e^{L_N(\chi(\gamma G_{\SS}(\cdot,v)+f))}\right]=\Ex_{N}\left[e^{L_N(\chi(\gamma G_{\SS}(\cdot,v)+f(v)))}\right]\Big(1+\OO\Big(\frac{\eta}{\iota}\fm^2\log N\big(1+\frac{1}{2-\gamma}\big)\Big)\Big).
\end{align*}
\end{proposition}

\begin{proof}
Define 
\begin{align*} 
F(t):=\log\Ex_{N}\big[e^{L_N(g_t)}\big],\quad {\rm where}\ g_t:=\chi\big(\gamma G_{\SS}(\cdot,v)+f\big)+t\big(f(v)-f\big)\chi,
\end{align*}
and denote $G_t:=g_t\circ\fu_{v}$. Note that $G_t\in\biasc{\eta,1,C\fm}$. By \eqref{eqn:1pt},
\begin{align*} 
F'(t)=\Ex_{N}^{g_t}\big[L_N(f(v)\chi-f\chi)\big]=\int_{\C}\chi(\fu_v(z))\big(f(v)-f(\fu_v(z))\big)\rho_{N,1}^{G_t,\star}(z)\,\rd\lambda(z).
\end{align*}
The integrand vanishes unless $|z|\lesssim\eta$. As in the proof of \eqref{eqn:1pt_int}, we define $\varepsilon:=CN^{-1/2} \sqrt{\fm+\log N}$. For $\varepsilon\leq|z|\lesssim\eta$, $|\rho_{N,1}^{G_t,\star}(z)|=\OO(\frac{\fm}{|z|^2})$ by Theorem \ref{thm:kernel_approx}, as in the proof of \eqref{eqn:1pt_int}. In addition, $|f(v)-f(\fu_v(z))|=\OO(|z|\frac{\fC}{\iota})$. Substituting these,
\begin{align*} 
\Big|\int_{\varepsilon\leq|z|\leq C\eta}\big(f(v)-f(\fu_v(z))\big)\rho_{N,1}^{G_t,\star}(z)\,\rd\lambda(z)\Big|=\OO\Big(\int_{0}^{C\eta}\frac{\fm}{r^2}\cdot r\frac{\fm}{\iota}\cdot r\,\rd r\Big)=\OO\Big(\frac{\eta}{\iota}\fm^2\Big).
\end{align*}
On the other hand, the one-point function bound in Theorem \ref{thm:final_bds} integrated over $\ball(0,\varepsilon)$ as in the proof of \eqref{eqn:1pt_int}, gives $\int_{\ball(0,\varepsilon)}|\rho_{N,1}^{G_t,\star}|\rd\lambda=\OO(\fm+\log N+\frac{\log N}{2-\gamma})$. Hence
\begin{align*} 
\Big|\int_{\ball(0,\varepsilon)}\big(f(v)-f(\fu_v(z))\big)\rho_{N,1}^{G_t,\star}(z)\,\rd\lambda(z)\Big|=\OO\Big(\frac{\varepsilon\fm}{\iota}\int_{\ball(0,\varepsilon)}|\rho_{N,1}^{G_t,\star}(z)|\,\rd\lambda(z)\Big)=\OO\Big(\frac{\varepsilon}{\iota}\fm^2\log N\big(1+\frac{1}{2-\gamma}\big)\Big)
\end{align*}
which completes the proof as $\varepsilon\lesssim \theta+N^{-1/2}\sqrt{\fm}\ll\eta$.
\end{proof}

\begin{lemma} \label{lem:Mellin}
Let $s\in\C$ with $\Re s>-1$, possibly depending on $N$, and $u\in\mathbb{S}$. Uniformly in $|s|\leq N^{1/4}$,
\[
\mathbb E_N\big[e^{-2s L_N(G_{\SS}(\cdot,u))}\big] = N^{\frac{s^2}{2}}  \frac{(2\pi)^{\frac s2} e^{-\frac{s(s+1)}{2}}}{{\rm G}(1+s)} (1+\OO(N^{-1/4})).
\]
\end{lemma}

\begin{proof} 
Using rotation invariance, we may assume that $u =\fu(\infty)$. Since $G_{\SS}(\fu(z),\fu(\infty))=\frac12\log(1+|z|^2)-\frac12$, we have
\[
\mathbb E_N\big[e^{-2sL_N(G_{\SS}(\cdot,u))}\big] =  \Ex_N\big[ {\textstyle\prod_{j=1}^N} (1+|z_j|^2)^{-s}\big] \,e^{sN} ,
\]
where the right-hand side denotes the expectation with respect to $\wt{\Prob}_N$ over the particles $(z_1,\dots,z_N)$. By Lemma \ref{lem:rad},
\[
\Ex_N\big[ {\textstyle\prod_{j=1}^N} (1+|z_j|^2)^{-s}\big]  
=  \prod_{j=1}^N  \frac{1}{B(j;N)} \int_0^1 r^{N-j+s} (1-r)^{j-1} \rd r = 
\prod_{j=1}^N \frac{B(j;N+s)}{B(j;N)}.
\]
In terms of $\Gamma$-function and ${\rm G}$-function, this gives
\begin{equation} \label{Mellin1}
\mathbb E_N\big[e^{-2sL_N(G_{\SS}(\cdot,u))}\big]  = e^{sN}  \prod_{j=1}^N
\frac{\Gamma(N+s+1-j)}{\Gamma(N+1-j)}
\frac{\Gamma(N+1)}{\Gamma(N+s+1)}
=   \left(\frac{\Gamma(N+1)}{\Gamma(N+s+1)}\right)^N
\frac{{\rm G}(N+s+1)e^{sN}}{{\rm G}(1+s){\rm G}(N+1)}
\end{equation}
To obtain the asymptotics of \eqref{Mellin1} uniformly in $s$, we use the following expansions that are uniform in $z\in\C$ with $\Re z>1$:
\begin{gather*}
\log\Gamma(1+z)=\Big(z+\frac12\Big)\log z-z+\frac{1}{2}\log(2\pi)+\frac{1}{12z}+\OO(|z|^{-3}),
\\
\log{\rm G}(1+z)=\Big(\frac{z^2}{2}-\frac{1}{12}\Big)\log z-\frac{3z^2}{4}+\frac{z}{2}\log(2\pi)+\zeta'(-1)+\OO(|z|^{-2}),
\end{gather*}
where $\log z$ denotes the principal branch. We apply them with $z=N$ and $z=N+s$. Since $\Re(N+s)\geq N/2$, all the remainders are $\OO(N^{-2})$. We conclude that
\begin{align*} 
\mathbb E_N\big[e^{-2sL_N(G_{\SS}(\cdot,u))}\big]
=\frac{1}{{\rm G}(1+s)}\exp\Big(\frac{s^2}{2}\log N+\Big(\frac{s^2}{2}-\frac{N^2}{2}-\frac N2-\frac1{12}\Big)\log\Big(1+\frac sN\Big)+\frac{Ns}{2}-\frac{3s^2}{4}+\frac s2\log(2\pi)
\\
+\frac{s}{12(N+s)}+\OO(N^{-2})\Big).
\end{align*}
Taylor expanding $\log(1+\frac sN)$, the exponent becomes
\[
\frac{s^2}{2}\log N+\frac s2\log(2\pi)-\frac{s(s+1)}{2}+\frac{s^3}{3N}+\frac{s^2}{4N}+\OO\Big(\frac{1+|s|^4}{N^2}\Big)
=\frac{s^2}{2}\log N+\frac s2\log(2\pi)-\frac{s(s+1)}{2}+\OO(N^{-1/4}). 
\]
where we used $|s|\leq N^{1/4}$.
\end{proof}

\begin{proof}[Proof of Theorem \ref{thm:FH}]
Denote
\begin{align*}
g:=h+\sum_{i=1}^{\fn}\gamma_iG_{\SS}(\cdot,v_i),\qquad c_i:=h(v_i)+\sum_{j:j\neq i}\gamma_jG_{\SS}(v_i,v_j),\qquad \Lambda:=(\fn+\fs)\,\fm\log N.
\end{align*}
We choose the localization scale $\eta:=\frac{\Lambda(N^{1/2}\iota)^{1/3}}{N^{1/2}}$. Since 
\begin{align*}
\frac{\Lambda^5}{N\eta^2}=\frac{\Lambda^3}{(N\iota^2)^{1/3}}=\cE\ll 1
\end{align*}
the condition of Proposition \ref{prop:localization} holds with an error term of $\OO(\cE)$. Since $\fm\leq \Lambda$ and $\Lambda^5\ll N\eta^2$, we have $\fm\ll N^{1/2}\eta$. Moreover $|\gamma_i|\leq \Lambda$ and $(2-\gamma_i)^{-1}\leq \Lambda\ll(N\iota^2)^{1/9}$, so the ranges of $\gamma_i$ and the conditions of Propositions \ref{prop:decoupling} and \ref{prop:freezing} hold. In addition, $|\gamma_i|\leq 2N^{1/4}$, as needed for Lemma \ref{lem:Mellin}.

Combining Propositions \ref{prop:localization}, \ref{prop:decoupling} and \ref{prop:freezing}, we obtain
\begin{align}
\log\Ex_{N}\big[e^{L_N(g)}\big]
&=\log\Ex_{N}\big[e^{L_N(\chi g)}\big]+\frac{1}{2}\inner{(1-\chi)g}{(1+\chi)g}+\OO(\cE) \nonumber
\\
&=\sum_{i=1}^{\fn}\log\Ex_{N}\big[e^{L_N(\chi_{i}g)}\big]+\frac{1}{2}\inner{(1-\chi)g}{(1+\chi)g}+\OO(\cE) \nonumber
\\
&=\sum_{i=1}^{\fn}\log\Ex_{N}\big[e^{L_N(\chi_{i}(\gamma_iG_{\SS}(\cdot,v_i)+c_i))}\big]+\frac{1}{2}\inner{(1-\chi)g}{(1+\chi)g}+\OO(\cE) \nonumber
\\
&=\sum_{i=1}^{\fn}\log\Ex_{N}\big[e^{\gamma_iL_N(G_{\SS}(\cdot,v_i))}\big]+R+\OO(\cE), \label{eqn:FH_proof1}
\end{align}
where
\begin{align*}
R:=\frac{1}{2}\inner{(1-\chi)g}{(1+\chi)g}-\frac{1}{2}\sum_{i=1}^{\fn}\inner{(1-\chi_{i})(\gamma_iG_{\SS}(\cdot,v_i)+c_i)}{(1+\chi_{i})(\gamma_iG_{\SS}(\cdot,v_i)+c_i)}.
\end{align*}
The error terms in the four equalities are justified as follows.
\begin{itemize}
\item[(i)] The first one is simply Proposition \ref{prop:localization}.
\item[(ii)] For the second one, because the supports of the $\chi_i$ are disjoint as $\eta\ll\delta$, we have $\chi g=\sum_i\chi_ig$. Moreover, we can write $\chi_ig=\gamma_i\Upsilon_{v_i}+\chi_if$ where $f:=h+\sum_{j}\gamma_j\Psi_{v_j}\in\cF_{\eta,C\fm}(\SS)$ since $\Upsilon_{v_i}$ is supported around $v_i$ and $\Psi_{v_j}=G_{\SS}(\cdot,v_j)$ around $v_i$ when $i\neq j$. Thus Proposition \ref{prop:decoupling} applies, with an error $\OO(N^{-D})$.
\item[(iii)] For the third one, we write $\chi_ig=\chi_i(\gamma_iG_{\SS}(\cdot,v_i)+F_i)$ where $F_i:=h+\sum_{j\neq i}\gamma_jG_{\SS}(\cdot,v_j)$. This gives $F_i(v_i)=c_i$, and we apply Proposition \ref{prop:freezing} with $F_i$ in place of $f$. Its conditions can be checked as follows: $\chi_iF_i=\chi_i(h+\sum_{j\neq i}\gamma_j\Psi_{v_j})\in\cF_{\eta,C\fm}(\SS)$, and $|\nabla_{\SS}F_i|\lesssim\fm/\iota$ on $\balls(v_i,2\eta)$ as $\iota\leq\delta$. The total error is 
\begin{align*} 
\sum_{i=1}^{\fn}\Big(\frac{\eta}{\iota}\fm^2\log N(1+\frac{1}{2-\gamma_i})\Big)\lesssim \frac{\Lambda(N^{1/2}\iota)^{1/3}}{N^{1/2}\iota}(\fn+\fs)^2\fm^2\log N \leq \frac{\Lambda^3}{(N^{1/2}\iota)^{2/3}}= \cE.
\end{align*}

\item[(iv)] The fourth one is the application of Proposition \ref{prop:localization} again. More explicitly, we apply \eqref{eqn:localization_ugly} for each $i\in[\![\fn]\!]$ with single singularity $v_i$ and the constant function $c_i$ in place of the smooth function. Together with the fact that $L_N(\gamma_iG_{\SS}(\cdot,v_i)+c_i)=\gamma_iL_N(G_{\SS}(\cdot,v_i))$ this gives the total error of size $\fn\cdot \frac{\Lambda^3}{N\eta^2}\ll\cE$.
\end{itemize}

It remains to compute $R$. Using the identity $\nabla_{\SS}((1-\chi)\psi)\cdot\nabla_{\SS}((1+\chi)\psi)=|\nabla_{\SS}\psi|^2-|\nabla_{\SS}(\chi \psi)|^2$, and the fact that the $\chi_i$ have disjoint supports, we can write the following which will be explained below:
\begin{align*}
2R&=\int_{\SS}\Big(|\nabla_{\SS}g|^2-\sum_{i=1}^{\fn}\big|\nabla_{\SS}\big(\gamma_iG_{\SS}(\cdot,v_i)\big)\big|^2\Big)\rd\sigma-\sum_{i=1}^{\fn}\int_{\SS}\Big(|\nabla_{\SS}(\chi_ig)|^2-\big|\nabla_{\SS}\big(\chi_i(\gamma_iG_{\SS}(\cdot,v_i)+c_i)\big)\big|^2\Big)\rd\sigma
\\
&=\inner{h}{h}+2\sum_{i=1}^{\fn}\gamma_i\inner{h}{G_{\SS}(\cdot,v_i)}+2\sum_{i<j}\gamma_i\gamma_j\inner{G_{\SS}(\cdot,v_i)}{G_{\SS}(\cdot,v_j)}+\OO\Big(\frac{\fn\fm^2\eta}{\iota}\Big)
\\
&=\inner{h}{h}+\sum_{i=1}^{\fn}\gamma_i\big(h(v_i)-\sigma(h)\big)+\sum_{i<j}\gamma_i\gamma_j\,G_{\SS}(v_i,v_j)+\OO(\cE).
\end{align*}

In the second equality, we expanded $|\nabla_{\SS}g|^2$ in the first integral and evaluated the second integral as follows. Note that on the support of $\chi_i$,
\begin{align*}
g-\big(\gamma_iG_{\SS}(\cdot,v_i)+c_i\big)=h-h(v_i)+\sum_{j\neq i}\gamma_j\big(G_{\SS}(\cdot,v_j)-G_{\SS}(v_i,v_j)\big).
\end{align*}
This function vanishes at $v_i$, has gradient $\OO(\fm/\iota)$ on $\balls(v_i,2\eta)$, as $\iota\leq\delta$. Hence it is $\OO(\fm\eta/\iota)$ there. Using the identity $|\nabla_{\SS}\psi_1|^2-|\nabla_{\SS}\psi_2|^2=\nabla_{\SS}(\psi_1-\psi_2)\cdot\nabla_{\SS}(\psi_1+\psi_2)$ to simplify the integrand, we can bound it by $\OO\big(\frac{\fm}{\iota}(\frac{|\gamma_i|}{|\cdot-v_i|}+\frac{\fm}{\eta})\big)$. Thus, its integral over the support of $\chi_i$ is $\OO(\frac{\fm^2\eta}{\iota})$. Summing over $i=1,\dots,\fn$ gives $\OO(\frac{\fn\fm^2\eta}{\iota})=\OO(\cE)$.

In the last equality, we used that $\inner{\psi}{G_{\SS}(\cdot,v)}=\frac{1}{2}\big(\psi(v)-\sigma(\psi)\big)$. This follows from \eqref{Green} by integration by parts. We apply this with $\psi=h$ and $\psi=G_{\SS}(\cdot,v_j)$ (for which $\sigma(\psi)=0$).

Substituting $R$ into \eqref{eqn:FH_proof1} and taking the exponential gives \eqref{eq:FH}, because $\inner{h}{h}=\int_{\SS}|\nabla_{\SS}h|^2\rd\sigma$ and $e^{\frac{\gamma_i\gamma_j}{2}G_{\SS}(v_i,v_j)}=\big(\frac{2e^{-1/2}}{|v_i-v_j|_{\R^3}}\big)^{\frac{\gamma_i\gamma_j}{2}}$ by the definition of $G_{\SS}$.
\end{proof}

\medskip
\begin{proof}[Sketch of the proof of Theorem \ref{thm:GMC}]
We use the general criterion for convergence to the GMC from \cite[Proposition 2.13]{CFLW}, in the form of \cite[Theorem 4.1]{BDHK25}. It is stated for domains in $\R^d$, but its proof is local and applies the same for $\SS$. We apply it with the mesoscopic scale $\varepsilon_N:=N^{-1/2+c}$, where $c>0$ is a fixed small constant.

Conditions (i)-(vii) concern terms of the form $\Ex_N\big[e^{L_N(h+\sum_{i}\gamma_i G_{\SS}(\cdot,v_i))}\big]$. These have a fixed number of isolated singularities separated by $\varepsilon_N$ and a linear combination of regularized Green functions on mesoscopic scale which plays the role of $h$. So, $h\in\cF_{\varepsilon_N,C\log N}(\SS)$. For these, Theorem \ref{thm:FH} applies with $\delta=\iota=\varepsilon_N$. Because $\fn$ is fixed and $\gamma_i$'s are fixed and less than $1$, $\fm=\OO(\log N)$ and $\fs =\OO(1)$. Thus, the error is $\OO(\cE)=\OO(N^{-c})$. Hence, the conditions (i)-(vii) follow similarly to the proof of \cite[Theorem 1.8]{BDHK25}.

The condition (viii) concerns a pair of points $u,v$ closer than the mesoscopic scale, i.e. $|u-v|_{\R^3}\leq\varepsilon_N$. There, by Cauchy-Schwarz inequality, and Lemma \ref{lem:Mellin} with $s=-\gamma$ and $s=-\frac{\gamma}{2}$ we get
\begin{align*}
\frac{\Ex_N\big[e^{\gamma\X_N(u)+\gamma\X_N(v)}\big]}{\Ex_N\big[e^{\gamma\X_N(u)}\big]\Ex_N\big[e^{\gamma\X_N(v)}\big]}\leq\frac{\Ex_N\big[e^{2\gamma\X_N(u)}\big]}{\Ex_N\big[e^{\gamma\X_N(u)}\big]^2}=\OO\big(N^{\frac{\gamma^2}{4}}\big).
\end{align*}
This is the place where we need the condition $\gamma<1$, to bound the numerator, a byproduct of the application of Cauchy-Schwarz inequality. Hence its integral over the region $\{(u,v)\in\SS^2:|u-v|_{\R^3}\leq\varepsilon_N\}$ is $\OO(N^{-1+\frac{\gamma^2}{4}+2c})$. Taking $c>0$ sufficiently small, this becomes bounded by the required upper bound given in condition (viii).
\end{proof}

\appendix

\section{Derivatives on $\SS$}\label{subsec:derivatives}

Let $\Pi_u :\R^3 \to T_u \mathbb S$ be the orthogonal projection onto the tangent space at $u\in \mathbb S$, i.e.,  $\Pi_u={\rm I}-uu^{\rm t}$ in matrix form. We define the spherical gradient for a smooth $f : \mathbb S \to \R$:
\begin{align} \label{eqn:nabla_S_defn}
\nabla_{\mathbb S}f(u)
= \Pi_u\nabla_{\R^3}F(u)
\end{align}
where $F$ is an arbitrarily chosen smooth extension of $f$ onto a neighbourhood of $\SS$ in $\R^3$.
If $X \in  T\mathbb S $ is a smooth tangent vector field, its covariant derivative is
\[
\nabla_Y^{\mathbb S}X
= \Pi (DX) Y,
\qquad Y\in T\mathbb S,
\]
where  $DX$ is the usual Jacobian matrix of (an extension of)
$X$.  The  divergence of the vector field $X \in  T\mathbb S $ is the trace:
\[
\operatorname{div}_{\mathbb S}X 
= \tr\big(\nabla^{\mathbb S}X\big)
= \tr\big(\Pi DX\Pi\big) .
\]
Then, the intrinsic Laplacian $  \Delta_{\mathbb S}=\operatorname{div}_{\mathbb S}(\nabla_{\mathbb S} \cdot)$
is 
\[
\Delta_{\mathbb S}f 
= \tr\big(\Pi D^2 F\Pi \big) , \qquad\text{$D^2F$ is the Hessian of $F(r):=f(\tfrac{r}{|r|})$}
\]
so that $\Pi D F= D F = \nabla_{\R^3} F$. For a general extension $F$, one has instead the corrected formula
\[
\Delta_{\mathbb S} f(u)
= \tr\big(\Pi_u D^2F(u)\Pi_u\big)
-
2u\cdot\nabla_{\R^3}F(u).
\]

Using the coordinates \eqref{stereo}:
\[
\partial \fu(z) = \mathfrak{v}(z) - \frac{\overline{z} \fu(z)}{1+|z|^2} , \qquad \mathfrak{v}(z) =\frac{(1,\,-\ii,\,\overline{z})}{1+|z|^2} . 
\]
Then, using that $|\fu(z)|_{\R^3}^2=1$ and $\fu(z) \cdot \partial \fu(z) =0$, one has $\mathfrak{v}(z) \cdot \fu(z) =\frac{\overline{z} }{1+|z|^2}  $
so that
\begin{equation} \label{confstruct2}
\partial \fu(z) \cdot \db \fu(z)  = |\mathfrak{v}(z)|_{\R^3}^2 - \tfrac{|z|^2}{(1+|z|^2)^2} =  2 \lambda(z) , \qquad \partial \fu(z) \cdot \partial \fu(z)= 0. 
\end{equation}
For any $v\in\SS$
\begin{align*} 
\partial\fu_{v}(z)\cdot\partialbar\fu_{v}(z)=(\partial(R_v\fu)(z))^{\rm T}\partialbar(R_v\fu)(z)=(\partial\fu(z))^{\rm T}R_v^{\rm T}R_v\partialbar\fu(z)=\partial\fu(z)\cdot\partialbar\fu(z)=2\lambda(z).
\end{align*}
and similarly $\partial\fu_{v}(z)\cdot\partial\fu_{v}(z)=0$.

Then, for a smooth function $f : \mathbb S \to \R$, one has
\begin{equation} \label{gradcoord}
\nabla_{\SS}f(\fu_{v}(z))=\frac{\Re\big(\partialbar(f\circ\fu_{v})(z)\partial\fu_{v}(z)\big)}{\lambda(z)}
\end{equation}
In particular, using \eqref{confstruct2}, one has
\begin{equation*} 
|\nabla_{\SS}f(\fu_{v}(z))|^2_{\R^3}=\frac{|\partialbar(f\circ\fu_{v})(z)|^2}{\lambda(z)}
\end{equation*}

Similarly, for a smooth vector field $X:\SS\to T\SS$, ($X(u)\in T_{u}\SS$), writing $X(\fu_{v}(z))=X_1(z)\partial_x\fu_{v}(z)+X_2(z)\partial_y\fu_{v}(z)$
in the coordinate frame and $\omega(z)=X_1(z)+\ii X_2(z)$, one has 
\begin{align*} 
X(\fu_{v}(z))=2\Re(\omega(z)\partial\fu_{v}(z)),\quad \diver_{\SS}X(\fu_{v}(z))=\frac{2\Re(\partial(\lambda \omega)(z))}{\lambda(z)}
\end{align*}
This follows by duality using \eqref{gradcoord}:
\begin{align*}
\int_{\mathbb S} X \cdot \nabla_{\mathbb S} f \, \rd \sigma  =  \int_{\C} 2\Re(\omega(z)\partial\fu_{v}(z))\cdot \Re\big(\partialbar(f\circ\fu_{v})(z)\partial\fu_{v}(z)\big) \frac{\rd^2z}{\pi}= \int_\C 2\Re\big( \omega(z) \, \partial (f\circ\fu_{v})(z) \big) \lambda(z)\frac{\rd^2 z}{\pi}
\\
= 2\Re\Big(\int_\C  \omega(z)\lambda(z) \, \partial (f\circ\fu_{v})(z)  \frac{\rd^2 z}{\pi}\Big)=-2\Re\Big(\int_\C   \, f(\fu_{v}(z)) \frac{\partial (\omega\lambda)(z)}{\lambda(z)}\lambda(z)  \frac{\rd^2 z}{\pi}\Big)=- \int_{\mathbb S}  \diver_{\mathbb S}X \, f \,\rd\sigma
\end{align*}
where, at step 2, we used \eqref{confstruct2}. 
Then, for a gradient $X = \nabla_{\mathbb S} f $, one has $\omega(z) = (2\lambda(z))^{-1} \partialbar{(f\circ\fu_{v})}(z) $ and, according to \eqref{gradcoord}, this implies that 
\begin{equation} \label{Laplacecoord}
\Delta_{\SS} f(\fu_{v}(z))=\frac{\Delta(f\circ\fu_{v})(z)}{\lambda(z)}.
\end{equation}

\section{Green function on $\mathbb S$}

We define the spherical Green function
\[
G_{\mathbb{S}} : (u, v)\in \mathbb{S}^2 \mapsto -\log |u-v|_{\R^3}+{\rm c} , \qquad {\rm c} = \log 2-\frac12 .  
\]
The Green function is normalized such that for $v\in \mathbb{S}$:
\begin{equation} \label{Green}
-\Delta_{\mathbb S} G_{\mathbb S}(\cdot,v) \rd \sigma = \frac12(\delta_v-\rd \sigma),
\qquad
\int_{\mathbb S}G_{\mathbb S}(u,v)\,\rd\sigma(u)=0.
\end{equation}
\eqref{Green} is a distributional identity between measures and the second condition determines the solution.

\begin{proof}[Proof of \eqref{Green}]
In stereographic coordinates \eqref{stereo}, for $z,w\in\hC$:  
\[
|\fu(z)-\fu(w)|_{\R^3}=\frac{2|z-w|}{\sqrt{(1+|z|^2)(1+|w|^2)}}.
\]
Consequently, in coordinates, the Green function 
\begin{align}\label{G3}
G_{\mathbb S}(\fu(z),\fu(w)) = \Phi(z,w) - \frac12 , \qquad 
\Phi(z,w) := - \frac12 \log\bigg( \frac{|z-w|^2}{(1+|z|^2)(1+|w|^2)} \bigg).
\end{align}   
Then, using \eqref{Laplacecoord} and Cauchy formula, we check that 
\[\begin{aligned}
-\Delta_z \Phi(z,w)  = \frac{1}{2}\bar\partial_z\frac{1}{z-w} - \frac12 \Delta \log(1+|z|^2) =\frac{\pi}2 \bigg( \delta_w(z) - \frac{1}{\pi(1+|z|^2)^2}\bigg) 
\end{aligned}\]
This yields the  distributional identity \eqref{Green} since the pull-back of $\rd\sigma$ is $\rd{\lambda}$. 
One can also check \eqref{Green} directly by computing $\nabla_{\mathbb S}G(\cdot,v)= \Pi\nabla_{\R^3}G(\cdot,v)$. 
Let $\infty = (0,0,1) \in \mathbb S$. To check the normalization condition \eqref{Green}, by rotation invariance, 
\[
\int_{\mathbb S}G_{\mathbb S}(u,v)\,\rd\sigma(u) = \int_{\mathbb S}G_{\mathbb S}(u,\infty)\,\rd\sigma(u)=0
\]
by appropriately choosing the constant ${\rm c}$.
\end{proof}

{\small
\bibliographystyle{alphaabbr}
\bibliography{references}
}

\end{document}